\documentclass[11pt]{article}
\usepackage[a4paper,margin=1in]{geometry}
\usepackage[T1]{fontenc}
\usepackage[utf8]{inputenc}
\usepackage{lmodern}
\usepackage{microtype}
\usepackage{amsmath,amssymb,amsthm,mathtools,mathrsfs}
\usepackage[dvipsnames]{xcolor}
\definecolor{RevisionDarkOrange}{RGB}{180,80,0}
\usepackage{tikz}
\usepackage[title]{appendix}
\usepackage{subcaption}
\usetikzlibrary{decorations.markings,arrows.meta}

\colorlet{ForestGreen}{black}
\colorlet{RevisionGreen}{black}

\usepackage{dsfont}
\usepackage[normalem]{ulem} 
\usepackage{cancel} 
\usepackage{enumitem}
\usepackage{booktabs}
\usepackage[colorlinks=true,linkcolor=black,citecolor=black,urlcolor=black]{hyperref}
\usepackage{graphicx}
\usepackage{bm}
\usepackage{float}
\usepackage[ruled,vlined]{algorithm2e}
\usepackage{listings}
\usepackage[nameinlink,capitalise,noabbrev]{cleveref}

\newcommand\restr[2]{{
\left.\kern-\nulldelimiterspace 
#1 
\vphantom{|} 
\right|_{#2} 
}}

\newcommand{\cava}[1]{{\textcolor{black}{#1}}}
\newcommand{\cavacomm}[1]{{\textcolor{black}{#1}}}

\newcommand{\ryo}[1]{{\textcolor{black}{#1}}}
\newcommand{\mathsout}[1]{%
  \mathchoice
    {\text{\sout{\(\displaystyle #1\)}}}%
    {\text{\sout{\(\textstyle #1\)}}}%
    {\text{\sout{\(\scriptstyle #1\)}}}%
    {\text{\sout{\(\scriptscriptstyle #1\)}}}%
}
\newcommand{\ryorev}[2]{%
  \ifmmode
    \textcolor{black}{\mathsout{#1}}%
    \;
    \textcolor{black}{#2}%
  \else
    \textcolor{black}{\sout{#1}}%
    ~
    \textcolor{black}{#2}%
  \fi
}

\lstdefinelanguage{Wolfram}{
  morekeywords={Get,Module,Integrate,Sin,Cos,Pi,Sqrt,If,Print,Simplify,FullSimplify,Sum,Table,
                Expand,Do,N,Coefficient,Part,Rule,SetDelayed,Set,Clear,MatrixForm,TrigReduce,
                List,With,Which,True,False,Null,Element,PositiveIntegers,Assuming},
  sensitive=true,
  morecomment=[s]{(*}{*)},
  morestring=[b]",
}
\hypersetup{
  colorlinks=true,
  linkcolor=black,
  citecolor=black,
  urlcolor=black,
  hypertexnames=false
}

\theoremstyle{plain}
\newtheorem{theorem}{Theorem}[section]
\newtheorem{lemma}[theorem]{Lemma}
\newtheorem{proposition}[theorem]{Proposition}
\newtheorem{corollary}[theorem]{Corollary}
\newtheorem{certifiedresult}[theorem]{Certified Result}

\theoremstyle{definition}
\newtheorem{definition}[theorem]{Definition}

\theoremstyle{remark}
\newtheorem{remark}[theorem]{Remark}

\SetKwInOut{Data}{Data}
\SetKwInOut{Result}{Result}
\SetKwInOut{Procedure}{Procedure}
\DontPrintSemicolon

\makeatletter
\let\c@algocf\c@theorem

\let\p@algocf\p@theorem
\makeatother

\theoremstyle{plain}

\newcommand{\introtheoremname}{}
\newtheorem*{introtheoreminner}{\introtheoremname}

\newcommand{\intropropositionname}{}
\newtheorem*{intropropositioninner}{\intropropositionname}

\newcommand{\introcorollaryname}{}
\newtheorem*{introcorollaryinner}{\introcorollaryname}

\newcommand{\R}{\mathbb{R}}
\newcommand{\N}{\mathbb{N}}
\newcommand{\dd}{\,\mathrm{d}}

\newcommand{\Tri}{\triangle}

\newcommand{\chg}[1]{#1}

\allowdisplaybreaks

\newtheorem{mainthm}{Theorem}

\title{\ryo{Topological obstructions that prevent us from hearing the shape of a triangular drum by three of its tones}}
\author{Lorenzo Cavallina\thanks{Graduate School of Science, Tohoku University, Sendai, Japan. E-mail: \texttt{cavallina.lorenzo.e6@tohoku.ac.jp}}
\and Ryoki Endo\thanks{Faculty of Science, Niigata University, Niigata, Japan. JSPS Research Fellow (PD). E-mail: \texttt{endo@m.sc.niigata-u.ac.jp}}
\and Xuefeng Liu\thanks{Division of Information and Mathematical Sciences, Tokyo Woman's Christian University, Tokyo, Japan. E-mail: \texttt{xfliu@lab.twcu.ac.jp}}}
\date{}

\renewcommand{\ryo}[1]{#1}
\renewcommand{\cavacomm}[1]{}
\newcommand{\liu}[1]{{\color{black}#1}}

\hypersetup{pdftitle={Topological obstructions that prevent us from hearing the shape of a triangular drum by three of its tones},pdfauthor={Lorenzo Cavallina, Ryoki Endo, Xuefeng Liu},allcolors=black}

\begin{document}
\maketitle

\begin{abstract}
We consider whether three Dirichlet eigenvalues determine a Euclidean
triangle up to congruence.  After normalization by similarity, the problem
is equivalent to the injectivity of a map from the two-dimensional moduli space
of triangles into \(\R^2\).  We prove that injectivity fails in the presence
of a collision between two of the selected eigenvalues at an interior point, a simple closed curve contained in
a level set (Type O configuration), or a junction in a level set with at least three arms (Type Y configuration), where the level sets are those of a ratio of two selected eigenvalues.
Exact multiplicities at
the \(30^\circ\!-\!60^\circ\!-\!90^\circ\) triangle yield an infinite family
of triples that do not determine a triangle.  We also give conditions on a
polygonal subdomain, expressed as strict inequalities for function values
and tangential derivatives, that imply one of the two level set
configurations.  Verification of these conditions for
\(\lambda_4/\lambda_1\) shows that \(\{1,4,k\}\) does not determine a
triangle for any
\(k\in\N\setminus\{1,4\}\).
\end{abstract}



\section{Introduction}\label{sec:intro}

Let \(\omega\subset\R^2\) be a bounded domain (connected open set).  We
consider the Dirichlet eigenvalue problem
\begin{equation*}
    \begin{cases}
        -\Delta u=\lambda u & \text{in }\omega,\\
        u=0 & \text{on }\partial\omega.
    \end{cases}
\end{equation*}
In weak form, this means finding \(u\in H_0^1(\omega)\), \(u\ne0\), such
that
\[
 \int_\omega\nabla u\cdot\nabla\varphi
 =
 \lambda\int_\omega u\varphi
 \qquad
 \text{for every }\varphi\in H_0^1(\omega).
\]
The corresponding eigenvalues form a discrete sequence
\[
 0<\lambda_1(\omega)<\lambda_2(\omega)
 \le\lambda_3(\omega)\le\cdots\longrightarrow\infty,
\]
where multiplicities are counted.

Kac's celebrated question~\cite{kac1966can} asks whether the Dirichlet
spectrum of a bounded planar domain determines its shape up to congruence.
Gordon, Webb, and Wolpert~\cite{gordon1992one} answered this question
negatively for general planar domains.  For triangles, however,
Durso~\cite{durso1990solution} proved that the full Dirichlet spectrum does
determine the triangle; see also Grieser and Maronna~\cite{grieser2013hearing}
for an elementary proof.

This naturally leads to a finite-dimensional inverse problem: how much of
the spectrum is needed to determine a triangle? 

A dichotomy appears when considering the case of three Dirichlet eigenvalues. 
Numerical simulations by Antunes and
Freitas~\cite{antunes2011inverse} suggest that the triple
\(\{\lambda_1,\lambda_2,\lambda_3\}\) determines a triangle, while, for instance, the triple
\(\{\lambda_1,\lambda_2,\lambda_4\}\) does not.  The existence of noncongruent triangular domains sharing the values of \(\{\lambda_1,\lambda_2,\lambda_4\}\) was
subsequently proved by G\'omez-Serrano and
Orriols~\cite{gomez2021any} using computer-assisted methods.

Throughout this paper, let $\mathbb{N}$ denote the set of positive integers. We propose the following definition.
\begin{definition}[Hearable triple]\label{def:hearable}
Let $i,j,k\in \N$ be \chg{pairwise distinct}.  We say that the triple $\{i,j,k\}$ is
\emph{hearable} if every pair of nondegenerate triangles
$\Tri_1,\Tri_2\subset\R^2$ satisfies
\begin{equation*}
\lambda_\ell(\Tri_1)=\lambda_\ell(\Tri_2)\ \text{for all }\ell\in\{i,j,k\}
\quad\text{implies}\quad
\Tri_1\text{ and }\Tri_2\text{ are congruent.}
\end{equation*}
We say that the triple $\{i,j,k\}$ is \emph{unhearable} otherwise.
\end{definition}
The aim of this paper is to study the mechanism behind unhearability and to provide a systematic way of constructing and characterizing unhearable triples.

It is worth noticing that in many cases, the unhearability of a triple $\{i,j,k\}$ follows from a testable condition on just two of its indices $\{j,k\}$.
We develop a general framework for deducing the unhearability of a triple $\{i,j,k\}$ from the topological properties of the level sets of the ratio of two of the corresponding eigenvalues $\lambda_j/\lambda_k$ viewed as a real-valued function on the moduli space of triangles (for the precise definition, see \eqref{moduli space}). 

We provide the following three main topological obstructions to hearability:
\begin{itemize}
    \item \textbf{Eigenvalue collision.} If there exists a scalene triangle for which   $\lambda_j=\lambda_k$, then $\{i,j,k\}$ is unhearable for all $i\in\mathbb{N}\setminus\{j,k\}$. See Corollary~\ref{cor:interior-collision}.
    \item \textbf{Type O configuration.} If a level set of $\lambda_j/\lambda_k$ contains a loop, then $\{i,j,k\}$ is unhearable for all $i\in\mathbb{N}\setminus\{j,k\}$. See Definition~\ref{def:typeO} and Theorem~\ref{thm:typeOY}. 
    \item \textbf{Type Y configuration.} If a level set of $\lambda_j/\lambda_k$ contains a junction with at least three arms, then $\{i,j,k\}$ is unhearable for all $i\in\mathbb{N}\setminus\{j,k\}$. See Definition~\ref{def:typeY} and Theorem~\ref{thm:typeOY}. 
\end{itemize}

We apply these criteria to exact interior eigenvalue collisions and to a validated Type~O or Type~Y configuration for \(\lambda_4/\lambda_1\).  
As a result, we obtain the following theorems.

\begin{mainthm}\label{thm:diabolical points for half equilateral triangle} Let \(N\in\N\), and write its prime factorization as \[ N=3^a \prod_{\nu=1}^s p_\nu^{b_\nu} \prod_{\mu=1}^t q_\mu^{c_\mu}, \qquad p_\nu\equiv1\pmod3,\quad q_\mu\equiv2\pmod3 \]
with \(a,s,t\in\mathbb N\cup\{0\}\) and
\(b_\nu,c_\mu\in\mathbb N\).

Furthermore, set
\begin{equation*}
r(N):=
\begin{cases}
\displaystyle
\left\lfloor \frac12\prod_{\nu=1}^s(b_\nu+1)\right\rfloor,
& \text{if all }c_\mu\text{ are even},\\[2ex]
0,
& \text{otherwise},
\end{cases}
\qquad
\nu(N):=1+\sum_{M=1}^{N-1}r(M).
\end{equation*}
If $r(N)\geq 1$, then
$\lambda=\frac{16}{9}\pi^2N$ is a Dirichlet eigenvalue of multiplicity
$r(N)$ for the \emph{hemi-equilateral triangle} with vertices
$(0,0)$, $(1,0)$, and $(\frac34,\frac{\sqrt3}{4})$.
Moreover,
\begin{equation*}
\frac{16}{9}\pi^2N
=
\lambda_{\nu(N)}
=
\lambda_{\nu(N)+1}
=
\dots
=
\lambda_{\nu(N)+r(N)-1}.
\end{equation*}
As a result, if $r(N)\geq2$, then $\{i,j,k\}$ is unhearable for all distinct $j,k\in\mathcal{B}$ and
$i\in\N\setminus\{j,k\}$,
where
\begin{equation*}
\mathcal{B}
:=
\{\nu(N),\nu(N)+1,\dots,\nu(N)+r(N)-1\}.
\end{equation*}
\end{mainthm}

Theorem~\ref{thm:diabolical points for half equilateral triangle} is based on the explicit expression of the spectrum of the \emph{hemi-equilateral triangle}, obtained in turn from that of the equilateral triangle given in \cite{mccartin2003eigenstructure}.

\begin{mainthm}\label{thm:14 O or Y}
The ratio $\lambda_4/\lambda_1$ admits a Type O or a Type Y configuration. As a result, $\{1,4,k\}$ is unhearable for all $k\in \N\setminus\{1,4\}$.     
\end{mainthm}
Theorem~\ref{thm:14 O or Y} is obtained via validated numerical techniques. In our proof, we make use of certified strict inequalities for function values and tangential derivatives on a polygonal boundary surrounding a candidate point.

The paper is organized as follows. In section~\ref{sec:setting}, we define the moduli space of triangles and give an equivalent characterization of hearability via the injectivity of a suitable map. In section~\ref{sec:boundary-obstruction}, we develop the theory of topological obstructions to hearability, namely eigenvalue collisions, Type O configurations, and Type Y configurations. Section~\ref{sec:half-eq} is devoted to the proof of Theorem~\ref{thm:diabolical points for half equilateral triangle}. Section~\ref{sec:computer-lambda41} describes the computer-assisted verification certificate used in the proof of Theorem~\ref{thm:14 O or Y} and the theoretical justification behind it.

\section{A Characterization of Hearable Triples}\label{sec:setting}

Define the
moduli space of triangles by
\begin{equation}\label{moduli space}
\Omega := \left\{ (s,t)\in\R^2:\ \frac{1}{2}\le s,\ t>0,\ s^2+t^2\le 1\right\}.
\end{equation}

Any triangle, up to rigid motions and scaling, can be identified with a unique point in $\Omega$. To this end, let $\Tri^p\subset\R^2$ denote the triangle with vertices $(0,0)$, $(1,0)$, and $p=(s,t)$. 
Up to rigid motions and scaling, we may normalize the longest side of a
triangle to be the segment joining $(0,0)$ and $(1,0)$.  
Choosing the orientation and, if necessary, interchanging the two endpoints
of the base, every triangle is then represented uniquely as $\Tri^p$ for some
$p\in\Omega$.
For $r>0$, the eigenvalues satisfy
\begin{equation}\label{eq:scaling}
\lambda_n(r\Tri)=r^{-2}\lambda_n(\Tri).
\end{equation}
Let $\mathring{\Omega}$ denote the interior of $\Omega$ in $\R^2$. The set of boundary points $\partial\Omega\cap\Omega$ parametrizes the isosceles triangles, while the set of interior points $\mathring\Omega$ corresponds to the set of scalene triangles.
We henceforth write $\lambda_k(p):=\lambda_k(\Tri^p)$ for $p\in\Omega$ and $k\in\N$.

For $p=(s,t)$, $\tilde p=(\tilde s,\tilde t)\in\Omega$, define
\begin{equation}\label{eq:def-S}
 S_{p,\tilde p}:=
 \begin{pmatrix}
  1&(\tilde s-s)/t\\[0.5ex]
  0&\tilde t/t
 \end{pmatrix}.
\end{equation}
Thus \(S_{p,\tilde p}(\Tri^p)=\Tri^{\tilde p}\).

Let $i,j,k\in\N$ be \chg{pairwise distinct}, and define
\begin{equation}\label{eq:Fijk}
F_{i,j,k}:\Omega\to\R^2,\qquad
F_{i,j,k}(p):=\left(\frac{\lambda_i(p)}{\lambda_k(p)},\ \frac{\lambda_j(p)}{\lambda_k(p)}\right).
\end{equation}
The following lemma characterizes hearability via the injectivity of
$F_{i,j,k}$.
\begin{lemma}[Injectivity criterion]\label{lem:injectivity}
Let $i,j,k\in\N$ be pairwise distinct.
The following statements are equivalent.
\begin{enumerate}[label=(\roman*)]
\item The map $F_{i,j,k}: \Omega \to \R^2$ is injective.
\item The triple $\{i,j,k\}$ is hearable in the sense of Definition~\ref{def:hearable}.
\end{enumerate}
\end{lemma}

\begin{proof}
{$(i) \Rightarrow (ii)$.}
Suppose that $F_{i,j,k}$ is injective on $\Omega$. Let $\Tri_1$ and $\Tri_2$ be two triangles such that $\lambda_\ell(\Tri_1) = \lambda_\ell(\Tri_2)$ for all $\ell \in \{i, j, k\}$. By the definition of the parameter space $\Omega$, there exist $p_m \in \Omega$ and scaling factors $\alpha_m > 0$ such that $\Tri_m$ is congruent to $\alpha_m \Tri^{p_m}$ for $m=1, 2$.

By \eqref{eq:scaling}, for \(m\in\{1,2\}\),
\[
\frac{\lambda_i(\Tri_m)}{\lambda_k(\Tri_m)} = \frac{\alpha_m^{-2}\lambda_i(p_m)}{\alpha_m^{-2}\lambda_k(p_m)} = \frac{\lambda_i(p_m)}{\lambda_k(p_m)} \quad \text{and}\quad
\frac{\lambda_j(\Tri_m)}{\lambda_k(\Tri_m)} = \frac{\alpha_m^{-2}\lambda_j(p_m)}{\alpha_m^{-2}\lambda_k(p_m)} = \frac{\lambda_j(p_m)}{\lambda_k(p_m)}.
\]
Hence \(\lambda_\ell(\Tri_1)=\lambda_\ell(\Tri_2)\) for
\(\ell\in\{i,j,k\}\) implies
\[
F_{i,j,k}(p_1) = \left( \frac{\lambda_i(p_1)}{\lambda_k(p_1)}, \frac{\lambda_j(p_1)}{\lambda_k(p_1)} \right) = \left( \frac{\lambda_i(p_2)}{\lambda_k(p_2)}, \frac{\lambda_j(p_2)}{\lambda_k(p_2)} \right) = F_{i,j,k}(p_2).
\]
By the injectivity of $F_{i,j,k}$, we must have $p_1 = p_2$. Furthermore, by assumption, $\lambda_i(\Tri_1) = \lambda_i(\Tri_2)$, whence $\alpha_1^{-2} \lambda_i(p_1) = \alpha_2^{-2} \lambda_i(p_2)$. Since $p_1 = p_2$, we obtain $\alpha_1 = \alpha_2$. Consequently, $\Tri_1$ and $\Tri_2$ are congruent.

{$(ii) \Rightarrow (i)$.} Suppose that $\{i,j,k\}$ is hearable. Let $p_1, p_2 \in \Omega$ satisfy $F_{i,j,k}(p_1) = F_{i,j,k}(p_2)$, which implies
\begin{equation}\label{eq:eq-of-ratio}
    \frac{\lambda_i(p_1)}{\lambda_k(p_1)} = \frac{\lambda_i(p_2)}{\lambda_k(p_2)} \quad \text{and} \quad \frac{\lambda_j(p_1)}{\lambda_k(p_1)} = \frac{\lambda_j(p_2)}{\lambda_k(p_2)}.
\end{equation}
Set $\alpha := \sqrt{\lambda_k(p_2)/\lambda_k(p_1)} > 0$, and define $\Tri_1 := \Tri^{p_1}$ and $\Tri_2 := \alpha \Tri^{p_2}$. Then we have
\[
\lambda_k(\Tri_2) = \alpha^{-2} \lambda_k(p_2) = \frac{\lambda_k(p_1)}{\lambda_k(p_2)} \lambda_k(p_2) = \lambda_k(p_1) = \lambda_k(\Tri_1).
\]
By \eqref{eq:eq-of-ratio}, it also follows that $\lambda_i(\Tri_1) = \lambda_i(\Tri_2)$ and $\lambda_j(\Tri_1) = \lambda_j(\Tri_2)$. Thus, since $\{i,j,k\}$ is hearable, $\Tri_1$ and $\Tri_2=\alpha\Tri^{p_2}$ must be congruent. Since $p_1$ and $p_2$ both belong to the normalized parameter space $\Omega$, the congruence of $\Tri^{p_1}$ and $\alpha \Tri^{p_2}$ implies $\alpha = 1$ and $p_1 = p_2$. Hence $F_{i,j,k}$ is injective.
\end{proof}

\section{Topological Obstructions to Hearability}
\label{sec:boundary-obstruction}

In this section, we give sufficient conditions for unhearability via the topological properties of the eigenvalue ratios seen as real-valued functions on $\Omega$. In particular, we discuss how eigenvalue collisions and Type O or Type Y configurations in the level set of $\lambda_j/\lambda_k$ give rise to unhearability.   

\subsection{Failure of openness, local extrema, and interior collisions}

{
Brouwer's invariance of domain yields a topological obstruction to
hearability from eigenvalue degeneracies in $\mathring\Omega$.
Throughout this section, $A\subset\mathring\Omega$ denotes \chg{a nonempty
set that is open in $\R^2$}.  For pairwise distinct indices
$i,j,k\in\N$, the set
\[
F_{i,j,k}(A)
=
\left\{
\left(
\frac{\lambda_i(p)}{\lambda_k(p)},
\frac{\lambda_j(p)}{\lambda_k(p)}
\right):\ p\in A
\right\}
\]
is the image of $F_{i,j,k}$ over $A$.

Lemma~\ref{lem:local-Lipschitz-eigenvalue} in Appendix~\ref{app:Lipschitz} shows that every ordered eigenvalue
\(p\mapsto\lambda_n(p)\) is locally Lipschitz on \(\mathring\Omega\).  Since \(\lambda_k>0\), the map \(F_{i,j,k}\) is continuous on \(\mathring\Omega\).

\begin{proposition}[Criterion for failure of openness]
\label{prop:boundary-obstruction}
Let $i,j,k\in\N$ be pairwise distinct, and let $A\subset\mathring\Omega$ be a nonempty open set.  If $F_{i,j,k}(A)$ is not open in $\R^2$, then the triple $\{i,j,k\}$ is unhearable.
\end{proposition}

\begin{proof}
We prove the contrapositive.  Assume that $\{i,j,k\}$ is hearable.  By Lemma~\ref{lem:injectivity}, the map
\[
F_{i,j,k}:\Omega\longrightarrow\R^2
\]
is injective.  Hence the restriction
\[
F_{i,j,k}|_A:A\longrightarrow\R^2
\]
is a continuous injective map from an open subset of $\R^2$ into $\R^2$.  Brouwer's invariance of domain therefore implies that $F_{i,j,k}|_A$ is an open map.  Thus $F_{i,j,k}(A)$ is open in $\R^2$, proving the contrapositive.
\end{proof}

\begin{corollary}[Local extrema of quotients of eigenvalues]
\label{cor:local-extremum-boundary}
Let $j,k\in\N$ be distinct.  Assume that there exists $p_0\in\mathring\Omega$ such that the function
\[
f(p):=\frac{\lambda_j(p)}{\lambda_k(p)}
\]
has a local maximum or a local minimum at $p_0$.  Then, for every $i\in\N\setminus\{j,k\}$, the triple $\{i,j,k\}$ is unhearable.
\end{corollary}

\begin{proof}
We consider the case where $p_0$ is a local maximum for $f$; the proof for a local minimum is analogous, with the inequality reversed.  Choose $r>0$ such that\footnote{Throughout the paper, $U\Subset V$ means that the set $U$ is compactly contained in $V$, that is, $\overline{U}$ is a compact subset of $V$.}

\[
A:=B_r(p_0)\Subset\mathring\Omega \]
and
\[
\frac{\lambda_j(q)}{\lambda_k(q)}
\le
\frac{\lambda_j(p_0)}{\lambda_k(p_0)}
\qquad
\text{for all }q\in A.
\]
Set
\[
Q_0:=F_{i,j,k}(p_0)
=
\left(
\frac{\lambda_i(p_0)}{\lambda_k(p_0)},
\frac{\lambda_j(p_0)}{\lambda_k(p_0)}
\right).
\]
Then $F_{i,j,k}(A)$ is contained in the set $H$, defined by
\[
H:=
\left\{
(x,y)\in\R^2:\ y\le \frac{\lambda_j(p_0)}{\lambda_k(p_0)}
\right\},
\]
and $Q_0\in\partial H$.  Hence no ball centered at $Q_0$ is contained in $F_{i,j,k}(A)$.  Since $Q_0\in F_{i,j,k}(A)$, the set $F_{i,j,k}(A)$ is not open in $\R^2$.  Apply Proposition~\ref{prop:boundary-obstruction}.
\end{proof}

\begin{corollary}[Interior eigenvalue collisions]
\label{cor:interior-collision}
Let $j,k\in\N$ be distinct.  If there exists $p_0\in\mathring\Omega$ such that
\[
\lambda_j(p_0)=\lambda_k(p_0),
\]
then, for every $i\in\N\setminus\{j,k\}$, the triple $\{i,j,k\}$ is unhearable.
\end{corollary}

\begin{proof}
Without loss of generality, we may assume $j<k$. As a result, we have
\[
0<\frac{\lambda_j(p)}{\lambda_k(p)}\le 1
\qquad
\text{for all }p\in\Omega.
\]
Thus the equality $\lambda_j(p_0)=\lambda_k(p_0)$ says that $\lambda_j/\lambda_k$ attains its global maximum at the interior point $p_0$.  Apply Corollary~\ref{cor:local-extremum-boundary}.
\end{proof}

\subsection{Level Set Obstructions: Type O and Type Y}\label{sec:typeOY}

Here we give a precise definition of Type~O and Type~Y configurations stated in the introduction. They provide global unhearability criteria, complementing
the local criteria stated in the previous subsection. Indeed, either configuration forces unhearability even when no exact eigenvalue collision is
available.

Set
\[
 \mathbb S^1:=\{(s,t)\in\R^2:s^2+t^2=1\}.
\]

\begin{definition}[Type O configuration]\label{def:typeO}
Let \(f:\Omega\to\R\).  We say that \(f\) has a Type~O configuration if there exist a continuous injective map \(\gamma:\mathbb S^1\to\mathring\Omega\) and a constant \(c\in\R\) such that
\[
f(\gamma(\theta))=c
\qquad\text{for every }\theta\in\mathbb S^1.
\]
\end{definition}

\begin{figure}[H]
    \centering
    \begin{tikzpicture}[scale=0.8, line cap=round,line join=round]

\tikzset{
  halo/.style   ={draw=black!40, line width=8pt, opacity=0.18},
  stroke/.style ={draw=black,    line width=2.2pt},
  bgcut/.style  ={draw=white,    line width=5.2pt, line cap=round} 
}

\def\LeftCoords{
  (0.0,0.0)
  (0.6,0.9)
  (1.8,1.15)
  (3.1,0.55)
  (3.8,-0.15)
  (3.0,-0.95)
  (1.8,-1.05)
  (0.6,-0.75)
}
\draw[halo]   plot[smooth cycle, tension=1.25] coordinates {\LeftCoords};
\draw[stroke] plot[smooth cycle, tension=1.25] coordinates {\LeftCoords};


\coordinate (A) at (9.30,1.05); 
\coordinate (I) at (8.95,1.05); 

\def\RightPath{
  (6.2,-0.1)
  .. controls (6.15,0.85) and (7.50,1.15) .. (8.55,1.05)
  .. controls (8.85,1.03) and (9.10,1.05) .. (A)
  .. controls (9.55,1.55) and (9.15,1.95) .. (8.85,1.55)
  .. controls (8.65,1.28) and (8.70,1.10) .. (I)
  .. controls (9.45,1.10) and (10.70,1.05) .. (12.15,0.25)
  .. controls (12.55,-0.55) and (11.80,-1.20) .. (10.90,-1.05)
  .. controls (9.30,-0.78) and (7.55,-1.15) .. (6.2,-0.1)
  -- cycle
}


\end{tikzpicture}
    \caption{A Type~O configuration formed by a closed curve contained in the level set $\{f=c\}$.}
    \label{fig:TypeO}
\end{figure}
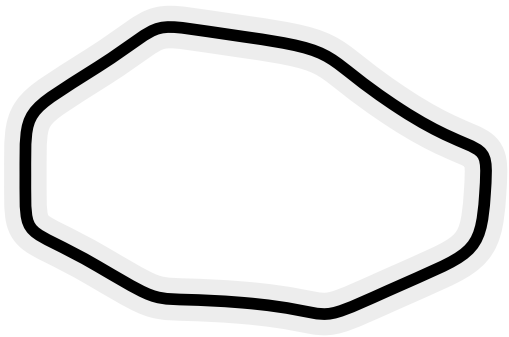

\begin{definition}[Type Y configuration]\label{def:typeY}
Let \(f:\Omega\to\R\).  We say that \(f\) has a Type~Y configuration if there exist a point \(p\in\mathring\Omega\), (at least) three continuous injective maps
\(\gamma_\ell:[0,1]\to\mathring\Omega\) for \(\ell=1,2,3\), and a constant \(c\in\R\), such that
\begin{enumerate}[label=(\roman*),leftmargin=2.2em]
\item \(\gamma_\ell(0)=p\) for \(\ell=1,2,3\);
\item \(\gamma_\ell([0,1])\cap\gamma_m([0,1])=\{p\}\) whenever \(\ell\ne m\);
\item \(f(\gamma_\ell(t))=c\) for every \(t\in[0,1]\) and \(\ell=1,2,3\).
\end{enumerate}
\end{definition}

\begin{figure}[H]
    \centering
    \begin{tikzpicture}[line cap=round,line join=round, scale=0.6]

\tikzset{
  halo/.style   ={draw=black!40, line width=8pt, opacity=0.18},
  stroke/.style ={draw=black,    line width=2.6pt},
  dir/.style    ={postaction={decorate},
                  decoration={markings,
                    mark=at position #1 with {\arrow{Stealth[length=6pt,width=7pt]}}
                  }},
}

\coordinate (P)  at (0,0);
\coordinate (L)  at (-4.4, 1.15);
\coordinate (R)  at ( 4.5, 1.10);
\coordinate (B)  at (-0.65,-3.15);

\def\PathL{
  (P)
  .. controls (-1.0,0.55) and (-2.3,0.95) .. (-3.3,0.80)
  .. controls (-3.9,0.70) and (-4.2,0.95) .. (L)
}
\def\PathR{
  (P)
  .. controls ( 1.1,0.35) and ( 2.4,0.80) .. ( 3.4,0.72)
  .. controls ( 4.0,0.67) and ( 4.25,0.85) .. (R)
}
\def\PathB{
  (P)
  .. controls (-0.45,-0.85) and (-1.25,-1.55) .. (-1.10,-2.25)
  .. controls (-0.95,-2.85) and (-0.85,-3.00) .. (B)
}

\draw[halo]   \PathL;
\draw[stroke] \PathL;
\draw[halo]   \PathR;
\draw[stroke] \PathR;
\draw[halo]   \PathB;
\draw[stroke] \PathB;

\draw[stroke,dir=0.62] \PathL;
\draw[stroke,dir=0.62] \PathR;
\draw[stroke,dir=0.58] \PathB;

\fill (L) circle (4pt);
\fill (R) circle (4pt);
\fill (B) circle (4pt);
\fill (P) circle (4.2pt);

\node[above=6pt] at (P) {$p$};
\node[above] at (-2.75,1.15) {$\gamma_2$};
\node[above] at ( 2.85,1.15) {$\gamma_3$};
\node[right] at ( -0.55,-1.80) {$\gamma_1$};

\end{tikzpicture}
    \caption{A Type~Y configuration formed by a component of $\{f=c\}$ with three arms meeting at $p$.}
    \label{fig:TypeY}
\end{figure}
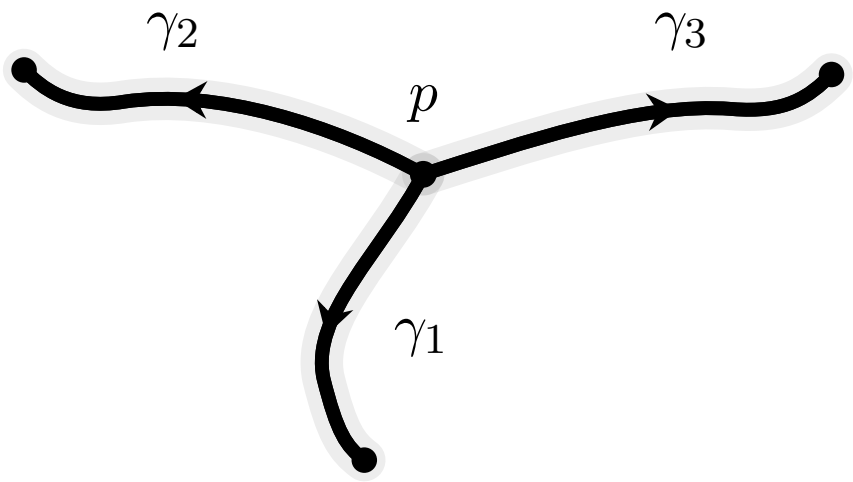

\begin{theorem}\label{thm:typeOY}
Let $j,k\in\N$ be distinct, and suppose that
\[
f:\Omega\to\R,
\qquad f(p)=\frac{\lambda_j(p)}{\lambda_k(p)},
\]
has either a Type~O or a Type~Y configuration.  Then, for every
\(i\in\N\setminus\{j,k\}\), the triple \(\{i,j,k\}\) is unhearable.
\end{theorem}

\begin{proof}
Fix \(i\in\N\setminus\{j,k\}\) and write \(g:=\lambda_i/\lambda_k\).
Lemma~\ref{lem:local-Lipschitz-eigenvalue} gives
\(f,g\in C(\Omega)\), that is $F_{i,j,k}\in C(\Omega)$.

\textcolor{black}{
Set 
\begin{equation*}
  X:=\begin{cases}
      \gamma(\mathbb{S}^1)\quad &\text{(Type O case),}\\
      \bigcup_{\ell=1}^3 \gamma_\ell([0,1])\quad &\text{(Type Y case)}.
  \end{cases}  
\end{equation*}
In either case, $X$ is a compact and connected subset of $\mathring\Omega$ by construction. Moreover, since any continuous bijection between a compact space and a Hausdorff space is a homeomorphism, $X$ is indeed homeomorphic to 
\begin{equation*}
    K:=\begin{cases}
        \mathbb{S}^1\quad &\text{(Type O case)},\\
        \{t\omega^n\;:\; t\in [0,1], \quad n=0,1,2\}\quad &\text{(Type Y case)},
    \end{cases}
\end{equation*}
for some $\omega\in \mathbb{C}\setminus\{1\}$ satisfying $\omega^3=1$.
Now assume, for the sake of contradiction, that the map $F_{i,j,k}=(g,f):\Omega\to \mathbb{R}^2$ is injective. 
Since $f$ is constant on $X$, the restriction $\restr{g}{X}:X\to \mathbb{R}$ is a continuous injection. Moreover, since any continuous bijection between a compact space and a Hausdorff space is a homeomorphism, $X$ is homeomorphic to $\restr{g}{X}(X)$. In particular, since $\restr{g}{X}$ is continuous, the image $\restr{g}{X}(X)$ must be a compact and connected subset of $\mathbb{R}$: in other words, $\restr{g}{X}(X)=[a,b]$ for some $a<b$.
The above yields
\begin{equation*}
   K\simeq X\simeq \restr{g}{X}(X) = [a,b],
\end{equation*}
where $\simeq$ denotes homeomorphism.
On the other hand, we claim that $K$ and $[a,b]$ cannot be homeomorphic because they behave differently after one point is removed. Indeed, by removing a point, $[a,b]$ splits into at most two connected components (exactly two when the removed point lies in the interior of $[a,b]$). In contrast, removing any point from a circle leaves it connected, and removing the junction point from a triple junction splits it into three connected components. This shows that $K$ cannot be homeomorphic to $[a,b]$, reaching the desired contradiction.  
}
\end{proof}

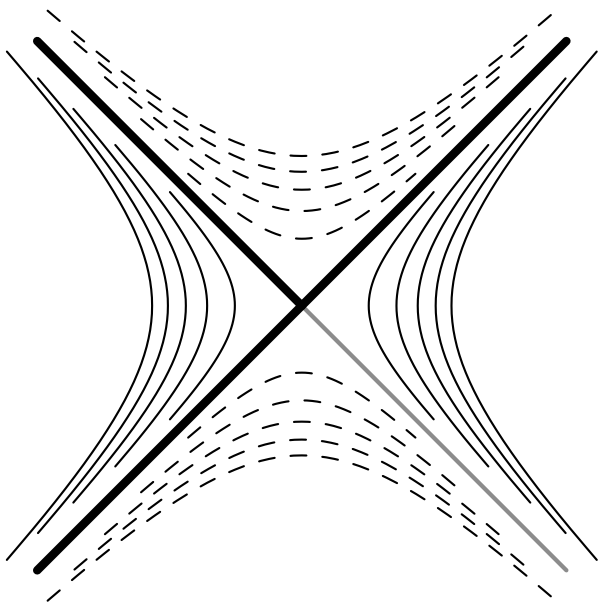
\begin{figure}[H]
    \centering
    \begin{tikzpicture}[scale=0.7, line cap=round, line join=round]

\draw[thick, gray!90] (-2.5,-2.5) -- (2.5,2.5);
\draw[thick, gray!90] (-2.5,2.5) -- (2.5,-2.5);
\draw[ultra thick, black] (-2.5,-2.5) -- (2.5,2.5);
\draw[ultra thick, black] (-2.5,2.5) -- (0.0,0.0);

\foreach \c in {0.4,0.8,1.2,1.6,2.0}{
    \pgfmathsetmacro{\a}{sqrt(\c)}
    \foreach \xs in {1,-1}{
        \draw[black!70!black, thin] 
            plot[domain=-1.3:1.3, smooth] ({\xs*\a*cosh(\x)}, {\a*sinh(\x)});
    }
}

\foreach \c in {0.4,0.8,1.2,1.6,2.0}{
    \pgfmathsetmacro{\a}{sqrt(\c)}
    \foreach \ys in {1,-1}{
        \draw[black!70!black, dashed, thin] 
            plot[domain=-1.3:1.3, smooth] ({\a*sinh(\x)}, {\ys*\a*cosh(\x)});
    }
}

\end{tikzpicture}
    \caption{A saddle point yields a Type~Y level set.}
    \label{fig:saddle}
\end{figure}

The following version of the Morse lemma determines the germ of a level set at a nondegenerate
critical point \cava{(see, for instance, \cite[Theorem 3.9]{Chu1991KuiperKuo} in the case $k=2$)}.

\begin{lemma}[Morse lemma]\label{lem:morse}
Let \(U\subset\R^2\) be open, let \(f\in C^2(U)\), and let \(p\in U\)
satisfy
\[
\nabla f(p)=0,
\qquad
\det D^2f(p)\ne0.
\]
Then there exist neighborhoods \(V\subset\R^2\) of \(0\) and \(W\subset U\)
of \(p\), a \(C^1\)-diffeomorphism \(\Phi:V\to W\) with \(\Phi(0)=p\),
and \(\varepsilon_1,\varepsilon_2\in\{-1,1\}\) such that
\[
f(\Phi(x_1,x_2))-f(p)
=
\varepsilon_1x_1^2+\varepsilon_2x_2^2
\qquad
\text{for all }(x_1,x_2)\in V.
\]
The number of negative signs among \(\varepsilon_1,\varepsilon_2\) equals
the number of negative eigenvalues of \(D^2f(p)\).
\end{lemma}

The sign of \(\det D^2f(p)\) determines the two cases in the next lemma.

\begin{lemma}[Nondegenerate critical points]
\label{lem:nondegenerate-critical-typeOY}
Let \(f:\Omega\to\R\), and let \(p\in\mathring\Omega\).
Assume that \(f\) is \(C^2\) in a neighborhood of \(p\) and satisfies
\[
\nabla f(p)=0,
\qquad
\det D^2f(p)\ne0.
\]
\begin{enumerate}[label=(\roman*),leftmargin=2.2em]
\item if \(\det D^2f(p)>0\), then \(f\) has a Type~O configuration;
\item if \(\det D^2f(p)<0\), then \(f\) has a Type~Y configuration.
\end{enumerate}
\end{lemma}

\begin{proof}
By Lemma~\ref{lem:morse}, there exist neighborhoods
\(0\in V\subset\R^2\) and \(p\in U\Subset\mathring\Omega\),
and a \(C^1\)-diffeomorphism
\[
\Phi:V\longrightarrow U,
\qquad
\Phi(0)=p,
\]
such that
\[
f(\Phi(x_1,x_2))-f(p)
=
\varepsilon_1x_1^2+\varepsilon_2x_2^2,
\qquad
\varepsilon_1,\varepsilon_2\in\{-1,1\}.
\]
Choose \(r>0\) such that \(\overline{B_r(0)}\subset V\).

If \(\det D^2f(p)>0\), the sign-count conclusion of
Lemma~\ref{lem:morse} gives
\(\varepsilon_1=\varepsilon_2=:\varepsilon\).  The map
\[
\gamma:\mathbb S^1\longrightarrow\mathring\Omega,
\qquad
\gamma(\theta):=\Phi(r\theta),
\]
is continuous and injective and satisfies
\[
f(\gamma(\theta))
=
f(p)+\varepsilon r^2
\qquad
(\theta\in\mathbb S^1).
\]
Thus \(f\) has a Type~O configuration.

If \(\det D^2f(p)<0\), the sign-count conclusion of
Lemma~\ref{lem:morse} gives one positive and one negative sign.  After
interchanging the coordinates if necessary, we may assume that $\varepsilon_1=1$ and $\varepsilon_2=-1$. We have
\[
f(\Phi(x_1,x_2))-f(p)=x_1^2-x_2^2.
\]
Set
\[
e_1:=\frac{1}{\sqrt2}(1,1),
\qquad
e_2:=\frac{1}{\sqrt2}(-1,-1),
\qquad
e_3:=\frac{1}{\sqrt2}(1,-1),
\]
and define
\[
\gamma_\ell:[0,1]\longrightarrow\mathring\Omega,
\qquad
\gamma_\ell(t):=\Phi(rte_\ell),
\qquad
\ell=1,2,3.
\]
Each \(\gamma_\ell\) is continuous and injective and satisfies
\[
\gamma_\ell(0)=p,
\qquad
f(\gamma_\ell(t))=f(p),
\qquad \ell=1,2,3.
\]
\[
\gamma_\ell([0,1])\cap\gamma_m([0,1])
=
\{p\}
\qquad
(\ell,m\in\{1,2,3\},\ \ell\ne m).
\]
Hence \(f\) has a Type~Y configuration.
\end{proof}

In particular, a nondegenerate saddle point produces a Type~Y
configuration.  The numerical level sets presented by G\'omez-Serrano and
Orriols for their counterexample to the hearability of
\(\{1,2,4\}\) in \cite{gomez2021any} are consistent with a saddle point of
\(\lambda_4/\lambda_1\).
Their proof instead uses a topological argument based on \(C^0\) estimates
and does not establish the existence of such a saddle point.

\section[Exact Interior Collisions at the 30-60-90 Triangle]{Exact Interior Collisions at the \(30^\circ\!-\!60^\circ\!-\!90^\circ\) Triangle}
\label{sec:half-eq}

In this section, we recall the explicit eigenpairs for the \(30^\circ\!-\!60^\circ\!-\!90^\circ\) hemi-equilateral triangle and derive a multiplicity formula, leading to the proof of Theorem~\ref{thm:diabolical points for half equilateral triangle}.

\subsection*{Setting}

Throughout this section, we fix
\[
p_0:=\left(\frac34,\frac{\sqrt3}{4}\right)\in\mathring{\Omega},
\]
and let \(\Tri^{p_0}\) denote the triangle with vertices
\((0,0)\), \((1,0)\), and \(p_0\).  This is a \(30^\circ\)--\(60^\circ\)--\(90^\circ\)
right triangle (\emph{hemi-equilateral triangle}) of area \(\sqrt3/8\).

It is worth noting that $\Tri^{p_0}$, although scalene, admits explicit expressions for both its Dirichlet eigenvalues and eigenfunctions as follows. We refer the interested reader to \cite[sections 7, 8.1, 8.2, and 11.1]{mccartin2003eigenstructure}.
\begin{lemma}[Explicit Dirichlet eigenpairs for the hemi-equilateral triangle]\label{lem:explicit eigenpairs for half equilateral triangle}
    The Dirichlet spectrum of $\Tri^{p_0}$ is given by
\begin{equation}\label{eq:app-explicit-eigs}
\lambda_{m,n}
=
\frac{16\pi^2}{9}\,(m^2+mn+n^2),
\qquad
(m,n\in\N,\ m>n \liu{\ge 1}),
\end{equation}
with eigenfunctions
\begin{align*}
u_{m,n}(x,y)
&=
\sin\!\left(\frac{2\pi}{3}(m-n)x\right)
\sin\!\left(\frac{2\pi}{\sqrt3}(m+n)y\right)
\nonumber\\
&\quad
+
\sin\!\left(\frac{2\pi}{3}(2m+n)x\right)
\sin\!\left(\frac{2\pi}{\sqrt3}n\,y\right)
\nonumber\\
&\quad
-
\sin\!\left(\frac{2\pi}{3}(m+2n)x\right)
\sin\!\left(\frac{2\pi}{\sqrt3}m\,y\right).
\end{align*}    
Furthermore, the family of eigenfunctions $\{u_{m,n}\}_{m>n}$ defined above forms a complete orthogonal system in $L^2(\Tri^{p_0})$.
\end{lemma}
\begin{proof}
Let \(T\) be the equilateral triangle with vertices
\((0,0)\), \((1,0)\), and \((1/2,\sqrt3/2)\). Odd extension
across the line through \((0,0)\) and \(p_0\) identifies the
Dirichlet eigenfunctions on \(\Tri^{p_0}\) with the corresponding reflection-odd
eigenfunctions on \(T\). 
The explicit antisymmetric modes in McCartin’s complete orthogonal eigenbasis (see \cite[Section 7]{mccartin2003eigenstructure}), expressed in the present coordinates, restrict to the functions \(u_{m,n}\) with \(m>n\ge1\). Consequently, these restrictions form a complete orthogonal system in \(L^2(\triangle^{p_0})\), and their eigenvalues are given by \eqref{eq:app-explicit-eigs}.
\end{proof}

Introduce the quadratic form
\begin{equation*}
Q(m,n):=m^2+mn+n^2.
\end{equation*}
Since \eqref{eq:app-explicit-eigs} depends on \((m,n)\) only through
\(Q(m,n)\), two eigenvalues are equal precisely when the corresponding
values of $Q$ are equal.
Hence, degeneracy occurs exactly when \(Q\) takes the same value for two
distinct pairs.

The following formula gives the number of representations by $Q$ in the
positive sector.
For $N\in\N$, set
\[
r_Q(N):=
\#\{(m,n)\in\N^2:\ m>n\ge1,\ Q(m,n)=N\}.
\]

\begin{proposition}[Representation formula for $r_Q(N)$]
\label{prop:rQ-factorization}
Let $a\in\N\cup\{0\}$, let $b_1,\ldots,b_s,c_1,\ldots,c_t$ be
positive integers, and let all primes in the two lists
$p_1,\ldots,p_s$ and $q_1,\ldots,q_t$ be pairwise distinct.  Assume that
$p_\nu\equiv1\pmod3$ and $q_\mu\equiv2\pmod3$, and set
\[
N=3^a\prod_{\nu=1}^s p_\nu^{b_\nu}\prod_{\mu=1}^t q_\mu^{c_\mu},
\]
Then
\begin{equation}\label{eq:rQ-factorization}
r_Q(N)=
\begin{cases}
\displaystyle
\left\lfloor \frac12\prod_{\nu=1}^s(b_\nu+1)\right\rfloor,
& \text{if all }c_\mu\text{ are even},\\[2ex]
0,
& \text{otherwise}.
\end{cases}
\end{equation}
\end{proposition}

\begin{proof}
Let
\[
\chi_3(d):=
\begin{cases}
1, & d\equiv1\pmod3,\\
-1, & d\equiv2\pmod3,\\
0, & 3\mid d.
\end{cases}
\]
The classical representation formula for the Eisenstein norm form
\cite[Eq.~(3)]{Hirschhorn2001} gives
\[
\mathcal R_Q(N):=\#\{(x,y)\in\mathbb Z^2:\ x^2+xy+y^2=N\}
=6\sum_{d\mid N}\chi_3(d).
\]
The automorphism group of $Q$ has order $12$, and the only representations
in the closed sector $m\ge n\ge0$ with smaller orbit size lie on the
boundary rays $(a,0)$ and $(a,a)$.  Define
\[
 \mathds 1_{\{N=\square\}}:=
 \begin{cases}1,&\text{if }N=a^2\text{ for some }a\in\N,\\0,&\text{otherwise},\end{cases}
 \qquad
 \mathds 1_{\{N=3\square\}}:=
 \begin{cases}1,&\text{if }N=3a^2\text{ for some }a\in\N,\\0,&\text{otherwise}.
 \end{cases}
\]
Then
\[
\mathcal R_Q(N)=12r_Q(N)+6\mathds 1_{\{N=\square\}}+6\mathds 1_{\{N=3\square\}},
\]
and therefore
\begin{equation}\label{eq:rQ-via-character}
r_Q(N)=\frac12\left(
\sum_{d\mid N}\chi_3(d)
-\mathds 1_{\{N=\square\}}
-\mathds 1_{\{N=3\square\}}
\right).
\end{equation}

From the factorization of $N$, multiplicativity gives
\[
\sum_{d\mid N}\chi_3(d)=
\begin{cases}
\displaystyle\prod_{\nu=1}^s(b_\nu+1),
& \text{if all }c_\mu\text{ are even},\\[1ex]
0,
& \text{otherwise}.
\end{cases}
\]
If some $c_\mu$ is odd, then $N$ is neither a square nor three times a square, and \eqref{eq:rQ-via-character} gives $r_Q(N)=0$.

Assume now that all $c_\mu$ are even.  If all $b_\nu$ are even, then exactly one of $\mathds 1_{\{N=\square\}}$ and $\mathds 1_{\{N=3\square\}}$ equals $1$, depending on the parity of $a$, and the product $\prod_{\nu=1}^s(b_\nu+1)$ is odd.  Thus
\[
r_Q(N)=\frac12\left(\prod_{\nu=1}^s(b_\nu+1)-1\right)
=
\left\lfloor \frac12\prod_{\nu=1}^s(b_\nu+1)\right\rfloor.
\]
If at least one $b_\nu$ is odd, then $N$ is neither a square nor three times a square, and the product is even.  Hence
\[
r_Q(N)=\frac12\prod_{\nu=1}^s(b_\nu+1)
=
\left\lfloor \frac12\prod_{\nu=1}^s(b_\nu+1)\right\rfloor.
\]
Thus \eqref{eq:rQ-factorization} holds.
\end{proof}

\medskip

We can now prove Theorem~\ref{thm:diabolical points for half equilateral triangle}.

\begin{proof}[Proof of Theorem~\ref{thm:diabolical points for half equilateral triangle}]
By Lemma~\ref{lem:explicit eigenpairs for half equilateral triangle} and the definition of \(r_Q\), the value
$(16\pi^2/9)N$ occurs in the spectrum of $\Tri^{p_0}$ exactly $r_Q(N)$
times, starting at the index $\nu(N)$.  Thus, any two indices in this block
give an interior eigenvalue collision at $p_0\in\mathring\Omega$.  The claim
follows from Corollary~\ref{cor:interior-collision}.
\end{proof}

\medskip

\section{A Computer-Assisted Proof for
\textcolor{black}{Theorem~\ref{thm:14 O or Y}}}
\label{sec:computer-lambda41}

\textcolor{black}{
In this section, we give a computer-assisted proof of
Theorem~\ref{thm:14 O or Y}.  The proof consists of the following two parts.
}

\medskip
\noindent\textbf{Part 1.}
\textcolor{black}{
We prove Corollary~\ref{cor:boundary-regular-path-separator}, which gives
sufficient conditions for an analytic function \(f\) to have either a
Type~O or a Type~Y configuration.  These conditions are expressed as
strict inequalities involving the values and first-order derivatives of \(f\),
and can therefore be checked by verified computation.
}

\medskip
\noindent\textbf{Part 2.}
\textcolor{black}{
We apply the criterion to
\(f_{41}:=\lambda_4/\lambda_1\).
To obtain sufficiently sharp bounds for the first-order derivative of $f_{41}$,
we estimate \(D\log f_{41}\) using the residual enclosure in
Lemma~\ref{lem:residual-value-derivative}.  The reason for 
estimating \(D\log f_{41}\) rather than \(Df_{41}\) is explained in
Remark~\ref{rem:whylog}.
}

\subsection{\textbf{Part 1:} Sufficient criteria for Type O or Type Y}
\label{sec:sublevel-criteria}

Let \(N\) be the interior of a simple polygon satisfying
\(\overline N\subset\mathring\Omega\).  Let \(\mathcal V(N)\) and
\(\mathcal E(N)\) be the sets of vertices and open edges of \(N\),
respectively.  For each
\(E\in\mathcal E(N)\), fix a nonzero tangent vector \(\tau_E\).
For \(f:\Omega\to\R\) and \(t\in\R\), set
\[
 X_t:=\{x\in\overline N:f(x)<t\},
 \qquad
 Y_t:=\{x\in\overline N:f(x)\le t\}.
\]
If \(f\) is differentiable at every \(x\in E\), set
\[
 D_{\tau_E}f(x):=\nabla f(x)\cdot\tau_E
 \qquad(x\in E).
\]
For a topological space \(A\), let \(\pi_0(A)\) denote the set of its
path components.
For \(x_-,x_+\in\overline N\), set
\[
 \Gamma(x_-,x_+):=
 \{\gamma\in C([0,1],\overline N):
   \gamma(0)=x_-,\ \gamma(1)=x_+\}.
\]

As shown in the following, the simultaneous triangulation theorem for semianalytic sets \cite[Theorem 1]{lojasiewicz1964triangulation} gives the
 finiteness required.

\begin{lemma}[Planar analytic level sets]
\label{lem:finite-analytic-level-graph}
Let \(f\) be real analytic in an open neighborhood of \(\overline N\),
and let \(c\in\R\).  If \(f|_N\not\equiv c\), then
\[
L_c:=f^{-1}(c)\cap\overline N
\]
is homeomorphic to a finite graph, with isolated vertices allowed.  Moreover, \(X_c\)
and \(Y_c\) have finitely many connected components, all of which are
path connected.
\end{lemma}

\begin{proof}
Apply the simultaneous triangulation theorem \cite[Theorem~1, pp.~463--464]{lojasiewicz1964triangulation}  to the finite family
\begin{equation*}
 \overline{N}, L_c, X_c, Y_c.   
\end{equation*}
Since $\overline{N}$ is compact, only finitely many simplices meet $\overline{N}$. Moreover, $L_c$ cannot contain a two-dimensional simplex: otherwise $f-c$ would vanish on a nonempty open set and hence, by analyticity and connectedness, identically on $N$. Thus $L_c$ is represented by a finite subcomplex of dimension at most one, in other words, a finite graph, with zero-dimensional components allowed. The same finite triangulation shows that $X_c$ and $Y_c$ have finitely many connected components and that every such component is path connected.
\end{proof}

For \(a<b\), let
\[
 C_a^-,C_a^+\in\pi_0(X_a),
 \qquad
 C_b\in\pi_0(X_b),
 \qquad
 C_a^-\ne C_a^+,
 \qquad
 C_a^-\cup C_a^+\subset C_b,
\]
and choose \(E\in\mathcal E(N)\) and
\(v\in\mathcal V(N)\cap\overline E\).
Figure~\ref{fig:sublevel-component-merger} illustrates this
configuration and the vector \(\tau_E\).

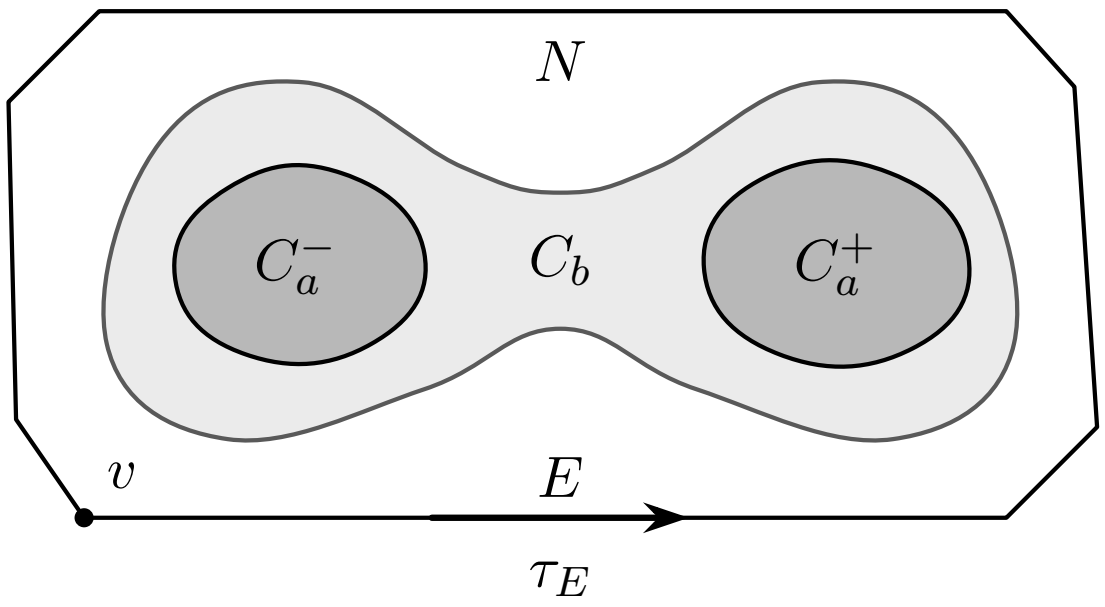
\begin{figure}[H]
  \centering
  \begin{tikzpicture}[x=1cm,y=1cm,line cap=round,line join=round]
  \draw[thick]
    (-3.60,-1.05) -- (-3.15,-1.70) -- (2.95,-1.70)
    -- (3.55,-1.10) -- (3.40,1.15) -- (2.95,1.65)
    -- (-3.05,1.65) -- (-3.65,1.05) -- cycle;
  \node at (0,1.32) {$N$};

  \filldraw[fill=black!8,draw=black!65,thick]
    plot[smooth cycle,tension=0.70] coordinates {
      (-3.00,-0.55) (-2.65,0.78) (-1.70,1.18)
      (-0.65,0.62) (0,0.45) (0.65,0.62)
      (1.70,1.18) (2.65,0.78) (3.00,-0.55)
      (2.20,-1.18) (0.90,-0.85) (0,-0.45)
      (-0.90,-0.85) (-2.20,-1.18)
    };
  \node[fill=black!8,inner sep=2pt] at (0,0) {$C_b$};

  \filldraw[fill=black!28,draw=black,thick]
    plot[smooth cycle,tension=0.82] coordinates {
      (-2.55,-0.10) (-2.20,0.48) (-1.45,0.58)
      (-0.90,0.05) (-1.25,-0.55) (-2.08,-0.62)
    };
  \node[fill=black!28,inner sep=2pt] at (-1.75,-0.02) {$C_a^-$};

  \filldraw[fill=black!28,draw=black,thick]
    plot[smooth cycle,tension=0.82] coordinates {
      (0.95,-0.05) (1.35,0.55) (2.18,0.58)
      (2.70,0.02) (2.33,-0.58) (1.45,-0.62)
    };
  \node[fill=black!28,inner sep=2pt] at (1.82,-0.02) {$C_a^+$};

  \fill (-3.15,-1.70) circle (1.8pt);
  \node at (-2.90,-1.42) {$v$};
  \node at (0,-1.43) {$E$};
  \draw[-{Stealth[length=3mm,width=2mm]},very thick]
    (-0.85,-1.70) -- (0.85,-1.70)
    node[midway,below=4pt] {$\tau_E$};
\end{tikzpicture}
  \caption{Sublevel components and boundary data on the polygon \(N\).}
  \label{fig:sublevel-component-merger}
\end{figure}

We will need the following form of Sard's theorem \cite[Theorem~6.10, p.~129]{lee2013smooth}.

\begin{lemma}[Sard's theorem]\label{lem:sard}
Let \(U\subset\R^2\) be open and \(f\in C^\infty(U)\), and let
\(|\cdot|\) denote Lebesgue measure.  Then
\[
 \bigl|\{f(x):x\in U,\ \nabla f(x)=0\}\bigr|=0,
\]
and every nonempty open interval contains a value \(c\) such that
\[
 \nabla f(x)\ne0
 \qquad(x\in U,\ f(x)=c).
\]
\end{lemma}

{

The following lemma is a variant of the implicit function theorem, formulated for use in the proof of Lemma \ref{lem:closed-sublevel-merger}; see \cite[\S8.5.2, Proposition~1]{Zorich2004}.
\begin{lemma}\label{implicit function theorem}
  Let $p_0=(x_0,y_0)\in\mathbb{R}^2$, and let $f$ be a real-valued function of class $C^1$ in an open
  neighbourhood $\mathcal{N}$ of $p_0$. Set $c:=f(p_0)$ and suppose that $\partial_y f(p_0)\neq0$. Then there
  exist $a,b>0$ and a function
  \[
    \varphi\colon I:=(x_0-a,x_0+a)\to J:=(y_0-b,y_0+b), \qquad \varphi(x_0)=y_0,
  \]
  such that $R:=I\times J\subset \mathcal{N}$ and the following hold.
  \begin{enumerate}[label=(\roman*),leftmargin=2.2em]
    \item $\{p\in R: f(p)=c\}=\{(x,\varphi(x)): x\in I\}$.
    \item $\varphi$ is of class $C^1$ on $I$. More generally, if $f$ is of class $C^k$ on $\mathcal{N}$ for some
      $k\in\{1,2,\dots\}\cup\{\infty,\omega\}$, where $C^\omega$ denotes the class of real analytic
      functions, then $\varphi$ is of class $C^k$ on $I$.
    \item $R\setminus\operatorname{graph}\varphi$ is the disjoint union of the two sets
      \[
        R^\pm:=\{(x,y)\in R:\ \pm\bigl(y-\varphi(x)\bigr)>0\},
      \]
      each of which is nonempty, open and connected; in fact $R^\pm$ is homeomorphic to $I\times(0,1)$.
    \item $\operatorname{sgn}\bigl(f-c\bigr)=\pm\operatorname{sgn}\partial_y f(p_0)$ on $R^\pm$.
      In particular, $f-c$ has opposite signs on the two sides of the graph of $\varphi$.
  \end{enumerate}
  Moreover, $\partial_y f$ does not vanish on $R$, and (i)--(iv) remain true if $a$ is replaced by
  any $a'\in(0,a)$ (with $b$ unchanged and $\varphi$ restricted to $(x_0-a',x_0+a')$).
\end{lemma}
 
\begin{proof}
  Let $\sigma:=\operatorname{sgn}\partial_y f(p_0)$, and let $\mathcal{N}'\subset \mathcal{N}$ be an open neighbourhood of
  $p_0$ on which $\sigma\,\partial_y f>0$. By \cite[\S8.5.2, Proposition~1]{Zorich2004} with $p=1$,
  applied to $f-c$ on $\mathcal{N}'$, there are $a,b>0$ with $R=I\times J\subset \mathcal{N}'$ and a function
  $\varphi\in C^1(I;J)$ such that (i) holds. Since $p_0\in R$ and $f(p_0)=c$, we have
  $\varphi(x_0)=y_0$.
 
  For (ii), let $f\in C^k(\mathcal{N})$, fix $x_1\in I$ and put $y_1:=\varphi(x_1)$. Then $(x_1,y_1)\in \mathcal{N}$,
  $f(x_1,y_1)=c$ and $\partial_y f(x_1,y_1)\neq0$. By \cite[\S8.5.2, Proposition~1]{Zorich2004} with
  $p=k$ if $k\in\mathbb{N}$, or by \cite[Theorem~6.1.2]{KrantzParks2013} applied to the Taylor series of
  $f-c$ at $(x_1,y_1)$ if $k=\omega$, there is a function $\psi$ of class $C^k$ on an open interval
  containing $x_1$ such that $\psi(x_1)=y_1$ and $f(x,\psi(x))=c$. By continuity, $(x,\psi(x))\in R$
  for $x$ near $x_1$, so $\psi=\varphi$ there by (i). Hence $\varphi$ is of class $C^k$ near every point
  of $I$; the case $k=\infty$ follows from the case $k\in\mathbb{N}$.
 
  For (iii), $R^\pm$ are open since $\varphi$ is continuous, and
  $(x,t)\mapsto\bigl(x,\varphi(x)+t(y_0\pm b-\varphi(x))\bigr)$ is a homeomorphism of $I\times(0,1)$
  onto $R^\pm$. For (iv), fix $x\in I$: since $\sigma\partial_y f>0$ on $R$, the function
  $y\mapsto\sigma(f(x,y)-c)$ is strictly increasing on $J$ and vanishes at $\varphi(x)$, so
  $\operatorname{sgn}(f-c)=\sigma\operatorname{sgn}(y-\varphi(x))$ on $R$. Finally, $R\subset \mathcal{N}'$ gives
  $\partial_y f\neq0$ on $R$, and (i)--(iv) persist when $a$ is decreased, since $\varphi$ still maps
  into $J$.
\end{proof}

}
\begin{remark}[The idea behind the criterion]
Our criterion detects a change in connectivity as the sublevel sets grow. Choose \(a<b\) and two points \(x_-,x_+\) that lie in different path components of \(X_a\), but in the same path component of \(X_b\). In Theorem~\ref{thm:boundary-regular-typeOY}, we establish the existence of a threshold \(c\in[a,b)\) at which these points still lie in different path components of \(X_c\), yet belong to the same path component of \(Y_c\). In other words, they can be joined by a path along which \(f\le c\), but not by one along which \(f<c\). Thus, admitting points of the level set \(f^{-1}(c)\) creates a connection between previously separate sublevel components (see Figure~\ref{fig:sublevel-merger-intuition}).
Lemma~\ref{lem:closed-sublevel-merger} below shows that such a merger forces a Type~O or a Type~Y configuration inside \(N\), unless \(f^{-1}(c)\) contains a vertex of \(N\) or meets an open edge at a point where the tangential derivative vanishes. Conditions ~\eqref{eq:boundary-regular-vertices}--\eqref{eq:boundary-regular-edges} exclude these boundary events throughout the interval \([a,b]\), so the precise value of \(c\) need not be determined.
Finally, Corollary~\ref{cor:boundary-regular-path-separator} provides a concrete way to verify the initial connectivity assumptions. A separator on which \(f>a\) keeps \(x_-\) and \(x_+\) in different components of \(X_a\), while a connecting path on which \(f<b\) places them in the same component of \(X_b\). Together with the boundary conditions, these requirements reduce the detection of a Type~O or Type~Y configuration to inequalities suitable for validated numerical verification.
\end{remark}

{\color{black}
\begin{figure}[H]
  \centering
  \includegraphics[width=0.65\linewidth]
    {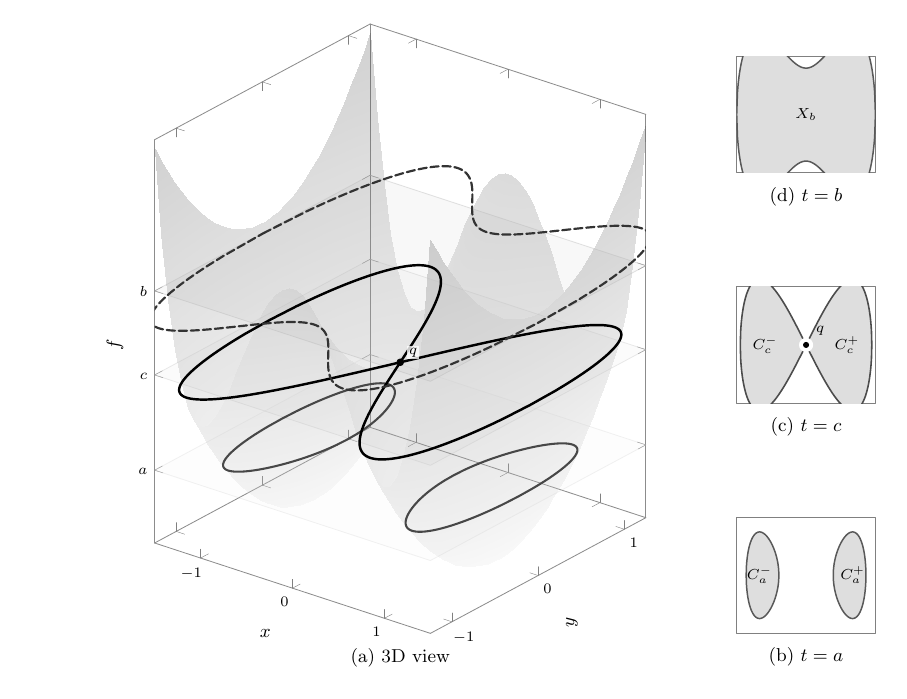}
  \caption{
  Sublevel-set merger as the level \(t\) increases.
  At \(t=a\), the points \(x_-\) and \(x_+\) belong to distinct
  path components of \(X_a\), whereas at \(t=b\) they belong to the
  same path component of \(X_b\).
  The value \(c\) is the first level at which the two components can
  be connected.
  \label{fig:sublevel-merger-intuition}
  }
\end{figure}
}
}

\cava{
The following lemma shows that a merger of connected components of the sublevel sets of $f$ in $\overline N$ at a given level $c$ forces the existence of a Type~O or Type~Y configuration inside $N$, unless $f^{-1}(c)$ contains a vertex of $N$ or a point on an edge of $N$ at which the tangential derivative of $f$ vanishes.
}

\begin{lemma}
\label{lem:closed-sublevel-merger}
Let \(f:\Omega\to\R\) be real analytic in an open neighborhood of
\(\overline N\), and let \(c\in\R\).  Suppose that
\[
 C_c^-,C_c^+\in\pi_0(X_c),
 \qquad
 D_c\in\pi_0(Y_c),
 \qquad
 C_c^-\ne C_c^+,
 \qquad
 C_c^-\cup C_c^+\subset D_c.
\]
Then at least one of the following holds:
\begin{enumerate}[label=(\roman*),leftmargin=2.2em]
\item \(f\) has a Type~O or a Type~Y configuration \cava{inside $N$};
\item there exists \(q\in\partial N\cap f^{-1}(c)\) such that
\[
 \begin{aligned}
  &\text{either } q\in\mathcal V(N)\\
  &\text{or}\quad\text{there exists } E\in\mathcal E(N)\text{ such that }
    \quad q\in E \quad\text{and}\quad D_{\tau_E}f(q)=0.
 \end{aligned}
\]
\end{enumerate}
\end{lemma}

\begin{figure}[H]
  \centering
  \captionsetup[subfigure]{skip=2pt}

  \begin{subfigure}[t]{0.49\textwidth}
    \centering
    \includegraphics[
      scale=0.82,
      trim=20pt 20pt 15pt 12pt,
      clip
    ]{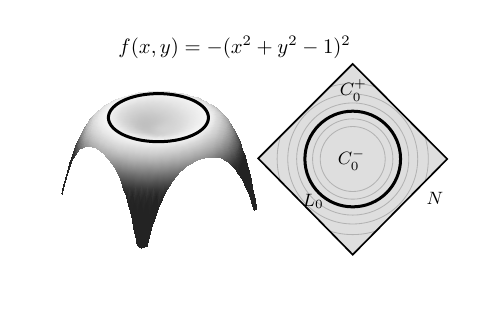}
    \caption{Type O configuration.}
    \label{fig:closed-sublevel-merger-a}
  \end{subfigure}
  \hfill
  \begin{subfigure}[t]{0.49\textwidth}
    \centering
    \includegraphics[
      scale=0.82,
      trim=15pt 22pt 25pt 12pt,
      clip
    ]{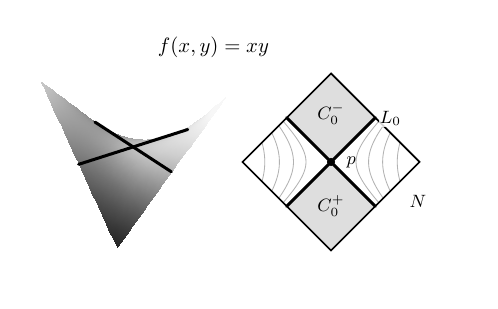}
    \caption{Type Y configuration.}
    \label{fig:closed-sublevel-merger-b}
  \end{subfigure}

  \vspace{0.5em}

  \begin{subfigure}[t]{0.49\textwidth}
    \centering
    \includegraphics[
      scale=0.82,
      trim=15pt 30pt 8pt 12pt,
      clip
    ]{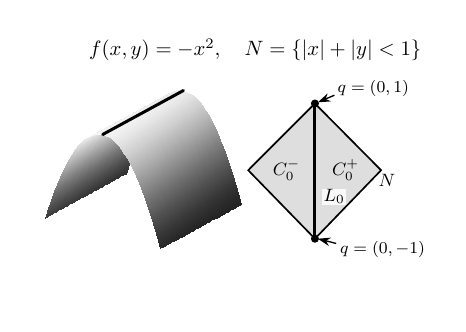}
    \caption{$q\in\mathcal V(N)$.}
    \label{fig:closed-sublevel-merger-c}
  \end{subfigure}
  \hfill
  \begin{subfigure}[t]{0.49\textwidth}
    \centering
    \includegraphics[
      scale=0.82,
      trim=8pt 34pt 25pt 12pt,
      clip
    ]{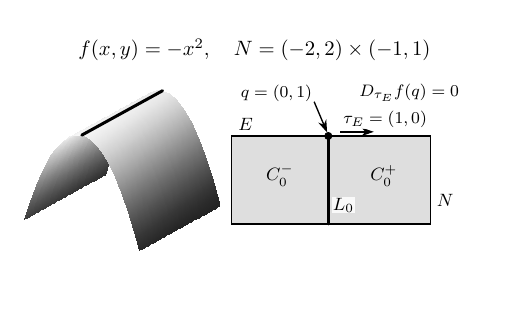}
\caption{$q\in E,\quad D_{\tau_E}f(q)=0$.}
    \label{fig:closed-sublevel-merger-d}
  \end{subfigure}

  \caption{\textcolor{black}{Examples of the alternatives in
  Lemma~\ref{lem:closed-sublevel-merger}
  under $C_c^-\ne C_c^+$ and
  $C_c^-\cup C_c^+\subset D_c$, with $c=0$.
  Panels (a) and (b) depict Type~O and Type~Y configurations in $L_c$;
  panels (c) and (d) depict the two cases in~\textup{(ii)}.}}
  \label{fig:closed-sublevel-merger}
\end{figure}

\textcolor{black}{Figure~\ref{fig:closed-sublevel-merger} illustrates these alternatives
by explicit examples.}

\begin{proof}
\cava{Set
\[
 L:=f^{-1}(c)\cap\overline N.
\]
If \(f|_N\equiv c\), then both Type~O and Type~Y configurations
occur inside \(N\). We may therefore assume that
\(f|_N\not\equiv c\).
By Lemma~\ref{lem:finite-analytic-level-graph}, \(L\) is
homeomorphic to a finite graph, possibly with isolated vertices.
We distinguish two cases according to whether \(L\) has isolated
vertices.}

\cava{\noindent \textbf{Step 1. When $L$ has an isolated vertex.\\}}
\cava{\noindent Suppose that \(L\) has an isolated vertex \(q\).
There are three cases:
\begin{equation*}
   a)\quad q\in N,\qquad b) \quad q\in \mathcal{V}(N),\qquad c) \quad q\in E \text{ for some } E\in \mathcal{E}(N).
\end{equation*}
}
\cava{In case $a)$}, choose a disk
\(B\Subset N\) \cava{centered at $q$} such that
\[
 \overline B\cap L=\{q\}.
\]
Since \(\overline B\setminus\{q\}\) is connected,
\(f-c\) has a fixed sign on it.  Let
\[
 \delta:=\min_{\partial B}|f-c|>0.
\]
By Lemma~\ref{lem:sard}, choose a regular value \(d\) such that
\[
 0<|d-c|<\delta,
 \qquad
 (d-c)(f(x)-c)>0
 \quad \text{for all }x\in \overline B\setminus\{q\}.
\]
Consequently,
\[
 \varnothing\ne f^{-1}(d)\cap \overline B
 \subset B,
 \qquad
 \nabla f\ne0\quad\text{on }f^{-1}(d)\cap \overline B.
\]
Thus \(f^{-1}(d)\cap \overline B\) is a nonempty (possibly disconnected) compact one-dimensional
manifold without boundary. In particular, it has a connected component homeomorphic to a circle (see \cite{gale1987classification}). \cava{Such a component gives a Type~O configuration in $B\Subset N$.}

\cava{In case $b)$, the first alternative in \textup{(ii)} holds. In case $c)$, let \(E\) be the edge whose relative interior contains \(q\). If \(D_{\tau_E}f(q)=0\), the second alternative in $(ii)$ holds. Otherwise, \cava{Lemma~\ref{implicit function theorem}} shows that \(f^{-1}(c)\) is locally a smooth curve through \(q\), transverse to \(E\). This curve contains points of \(N\) arbitrarily close to \(q\), contradicting the assumption that \(q\) is isolated in \(L\). 
} 

\cava{\noindent \textbf{Step 2. When $L$ has no isolated vertices.\\}}
\cava{
We now consider the case where \(L\) has no isolated vertices.
We may assume that alternative $(ii)$ does not hold.
Thus every point \(q\in L\cap\partial N\) lies in the relative
interior of an edge \(E\) and satisfies \(D_{\tau_E}f(q)\ne0\).
By \cava{Lemma~\ref{implicit function theorem}}, \(L\) is locally a single arc
with endpoint \(q\), meeting \(E\) transversely.}

\cava{At every point \(q\in L\cap N\), {the local level set is a
\(2m\)-star (that is, it is locally homeomorphic to the set
\(\{z\in \mathbb{C}\;:\; z^{2m}\in [0,1]\}\)) for some integer \(m\ge1\)}, by
\cite[Theorem~3.1]{espin2015analytic} applied to \(f-c\).
If \(m\ge2\) at some such point, three sufficiently short arms
meeting there give a Type~Y configuration inside \(N\).
We may therefore assume that \(m=1\) at every point of \(L\cap N\).}

\cava{It follows that every connected component of \(L\) is either
a simple closed curve contained in \(N\), or an arc whose
endpoints lie on \(\partial N\) and whose remaining points
lie in \(N\).
A component of the first kind gives a Type~O configuration.
Thus, it remains to consider the case
\[
 L=A_1\sqcup\cdots\sqcup A_r,
\]
where the \(A_j\) are pairwise disjoint properly embedded arcs,
each meeting \(\partial N\) transversely at both endpoints.
We will show that this remaining case contradicts the hypotheses.
}

\cava{Reasoning as we did in cases $b)$ and $c)$ of Step~1 above, without loss of generality, we can further assume that 
all endpoints lie in $\partial N\setminus\mathcal{V}(N)$, no two distinct arcs $A_i$ and $A_j$ share the same endpoint, and each arc meets an edge $E$ transversally at some point where $D_{\tau_E} f$ does not vanish.
A triangulation compatible with \((\overline N,\partial N,L)\)
provides pairwise disjoint relative regular neighborhoods
\(U_1,\ldots,U_r\) of the arcs \(A_1,\ldots,A_r\), respectively,
relatively open in \(\overline N\), satisfying
\[
 U_j\cap L=A_j,
 \qquad
 U_j\setminus A_j=U_j^-\sqcup U_j^+,
 \qquad
 U_j^\pm\text{ are connected},
\]
for every \(j=1,\ldots,r\).
} 

Let $q\in \partial N\setminus \mathcal{V}(N)$ be an endpoint of $A_j$. As $D_{\tau_E}f(q)\ne 0$, \cava{Lemma~\ref{implicit function theorem}} shows that $f-c$ has opposite signs on the two local sides of $A_j$ near $q$. Since each $U_j^\pm$ is connected and disjoint from $L$, $f-c$ has a constant sign on $U_j^\pm$. After exchanging their labels if necessary,
\begin{equation*}
f-c<0 \text{ on } U_j^-,\quad 
f-c>0 \text{ on } U_j^+.
\end{equation*}

For \(C\in\pi_0(X_c)\), define
\[
 Z_C:=
 C\cup
 \bigcup_{
\substack{ j=1,\dots,r\\ U_j^-\subset C}}A_j.
\]
Each \(U_j^-\) lies in a unique component \(C_j\) of \(X_c\).
Every point of \(A_j\) belongs to the closure of \(C_j\), and no other component of \(X_c\) accumulates at any point of \(A_j\), since \(U_j\cap X_c=U_j^-\).
As components are closed in \(X_c\),
\[
 Z_C=C\cup\bigcup_{
 \substack{
 j=1,\dots,r\\
 C_j=C}}
 A_j=\overline C^{\,Y_c},
 \qquad
 Y_c=\bigsqcup_{
 C\in\pi_0(X_c)}Z_C.
\]
Since \(\pi_0(X_c)\) is finite, each \(Z_C\) is both closed and open in
\(Y_c\).  Hence \(C_c^-\) and \(C_c^+\) are contained in distinct
components of \(Y_c\), contrary to
\(C_c^-\cup C_c^+\subset D_c\).
\end{proof}

\cava{
Lemma~\ref{lem:closed-sublevel-merger} is our main tool for establishing
the existence of Type~O or Type~Y configurations in a given region.
In practice, however, the precise level at which a merger occurs may
be difficult to identify. The following theorem avoids this difficulty:
under suitable assumptions on the boundary behavior of $f$, it suffices
to find two levels $a<b$ such that two distinct components of $X_a$
are contained in a single component of $X_b$.}

\begin{theorem}
\label{thm:boundary-regular-typeOY}
Let \(f:\Omega\to\R\) be real analytic in an open neighborhood of
\(\overline N\), and let \(a<b\).  Assume that
\begin{equation}
\label{eq:boundary-regular-vertices}    
f(v)\notin[a,b]\quad \text{for all }v\in\mathcal V(N),
\end{equation}
and for any $E\in\mathcal E(N)$ such that $E \cap f^{-1}([a,b])\not=\emptyset$,
\begin{equation}
 \label{eq:boundary-regular-edges}
D_{\tau_E}f(x)\ne0\quad  \text{for all }x\in E\cap f^{-1}([a,b]).
\end{equation}
If two distinct components of \(X_a\) are contained in one component of
\(X_b\), then \(f\) has a Type~O or a Type~Y configuration \cava{inside $N$}.
\end{theorem}

\begin{figure}[H]
  \centering
  \includegraphics{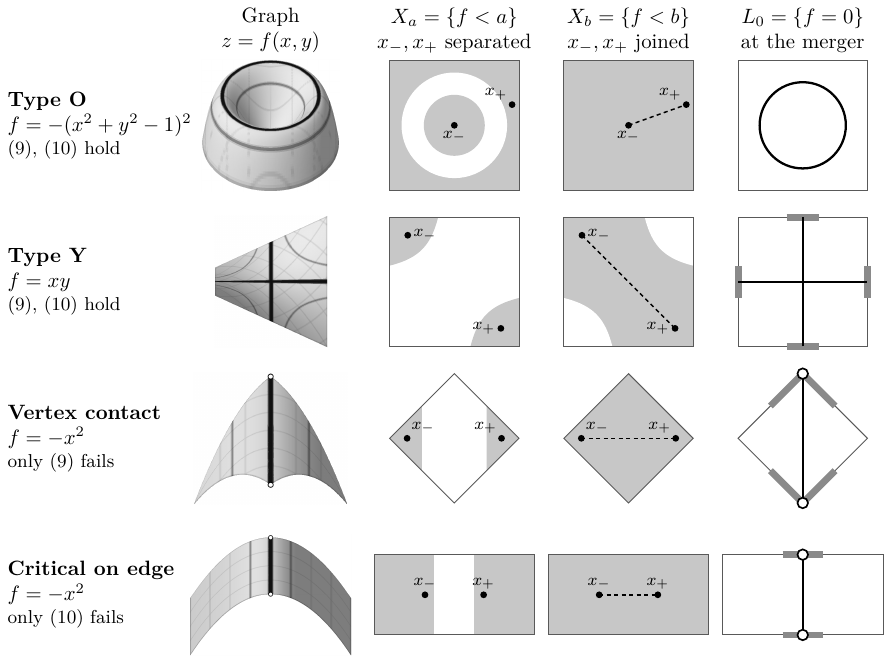}
  \caption{{For $a=-1/4$ and $b=1/4$, the points $x_-$ and $x_+$
(both marked \textcolor{black}{$\bullet$}) lie in distinct components of $X_a$
and are joined in $X_b$ by the dashed path (\textcolor{black}{\mbox{-\,-\,-}}).
In the last column, the black line (\textcolor{black}{\rule[0.5ex]{1.2em}{0.5pt}})
denotes $L_0$ and the thick grey line (\textcolor{gray}{\rule[0.4ex]{1.2em}{1.8pt}})
denotes $\partial N\cap f^{-1}([a,b])$.
An open circle (\textcolor{black}{$\circ$}) marks a boundary point
where the indicated condition fails.}}
  \label{fig:theorem-boundary-merger}
\end{figure}

{Figure~\ref{fig:theorem-boundary-merger}
illustrates Theorem~\ref{thm:boundary-regular-typeOY} for Type~O (row~1)
and Type~Y (row~2). Condition~\eqref{eq:boundary-regular-vertices} fails
in row~3 and condition~\eqref{eq:boundary-regular-edges} in row~4.}

\begin{proof}
Choose \(x_\pm\) in the two components of \(X_a\), and set
\[
 c:=\inf_{\gamma\in\Gamma(x_-,x_+)}
       \max_{s\in[0,1]}f(\gamma(s)).
\]
Lemma~\ref{lem:finite-analytic-level-graph} and the assumptions give
\[
 \{\gamma\in\Gamma(x_-,x_+):\gamma([0,1])\subset X_a\}=\varnothing,
 \qquad
 \{\gamma\in\Gamma(x_-,x_+):\gamma([0,1])\subset X_b\}\ne\varnothing.
\]
In particular, there exists a path $\gamma_0$ in the right set above, whence $a\le c\le \max f\circ \gamma_0 <b$.
Let \(C_c^\pm\in\pi_0(X_c)\) contain \(x_\pm\).
If \(C_c^-=C_c^+\), a path $\gamma_1$ satisfying $\gamma_1([0,1])\subset X_c$ joining \(x_-\) to \(x_+\) has
\(\max f\circ \gamma_1<c\), contrary to the definition of \(c\). Thus
\[
 C_c^-\ne C_c^+.
\]
On the other hand, for all $n\in \N$, $x_-$ and $x_+$ belong to the same path component of $Y_{c+1/n}$. Indeed, if that were not the case, no path $\gamma$ from $x_-$ to $x_+$ would lie entirely inside $Y_{c+1/n}$. As a result, $\max f\circ \gamma > c+1/n$. Taking the infimum over all paths connecting $x_-$ to $x_+$ gives $\inf_\gamma \max f\circ \gamma \ge c+1/n >c$, contradicting the definition of $c$.

For \(n\in\N\), let \(K_n\in\pi_0(Y_{c+1/n})\) contain \(x_-\) and
\(x_+\).  By Lemma~\ref{lem:finite-analytic-level-graph}, path components and
connected components of \(Y_{c+1/n}\) coincide. Since \(Y_{c+1/n}\)
is closed in the compact set \(\overline N\), each \(K_n\) is compact.
These components are nested, since \(Y_{c+1/(n+1)}\subset Y_{c+1/n}\)
and each contains \(x_-\). Thus
\[
 K_{n+1}\subset K_n,
 \qquad
 K:=\bigcap_{n\ge1}K_n
 \ \text{is compact and connected},
 \qquad
 \{x_-,x_+\}\subset K\subset Y_c.
\]
Let \(D_c\) be the connected component of \(Y_c\) containing \(K\); it is path connected by Lemma~\ref{lem:finite-analytic-level-graph}.  Since each \(C_c^\pm\) is a
connected subset of \(Y_c\) meeting \(K\),
\[
 C_c^-\cup C_c^+\subset D_c.
\]
Moreover, \(c\in[a,b)\) and
\eqref{eq:boundary-regular-vertices}--\eqref{eq:boundary-regular-edges}
imply
\[
f(q)\ne c \quad \text{for }q\in \mathcal{V}(N),
 \qquad
 D_{\tau_E}f(q)\ne0
 \quad
 \text{ for } E\in\mathcal E(N),\
       q\in E\cap f^{-1}(c).
\]
Alternative \textup{(ii)} of
Lemma~\ref{lem:closed-sublevel-merger} is therefore impossible, and
alternative \textup{(i)} proves the assertion.
\end{proof}

\cava{
Finally, the following corollary provides a concrete geometric
criterion for verifying the sublevel-set connectivity assumptions
of Theorem~\ref{thm:boundary-regular-typeOY}. Once a suitable
polygonal separator and connecting path have been chosen, these
assumptions follow from explicit strict inequalities involving $f$.
This formulation is particularly well suited to validated numerics
and will be used later to rigorously certify the existence of
Type~O or Type~Y configurations for $f=\lambda_4/\lambda_1$.}

\begin{corollary}
\label{cor:boundary-regular-path-separator}
Let \(f:\Omega\to\R\) be real analytic in an open neighborhood of
\(\overline N\), and let \(a<b\).  Let
\(\sigma:[0,1]\to\overline N\) be continuous, injective, and piecewise
affine, and let \(x_-,x_+\in N\setminus\sigma([0,1])\).  Suppose that
\[
 \sigma((0,1))\subset N,
 \qquad
 \sigma(0),\sigma(1)\in\partial N,
 \qquad
 \gamma([0,1])\cap\sigma([0,1])\ne\varnothing
 \quad\text{for every }\gamma\in\Gamma(x_-,x_+).
\]
Let \(\rho:[0,1]\to N\) be continuous and piecewise affine and satisfy
\[
 \rho(0)=x_-,
 \qquad
 \rho(1)=x_+.
\]

Suppose that
\[
 \begin{aligned}
  f(v)&\notin[a,b]
  && \text{for all }v\in\mathcal V(N),\\
  D_{\tau_E}f(x)&\ne0
  &&\text{for all }E\in\mathcal E(N),\ x\in E\cap f^{-1}([a,b]).
 \end{aligned}
\]
If
\[
 \max\{f(x_-),f(x_+)\}<a
 <\inf_{\sigma([0,1])}f,
 \qquad
 \sup_{\rho([0,1])}f<b
\]
then \(f\) has a Type~O or a Type~Y configuration \cava{inside $N$}.
\end{corollary}

\begin{proof}
From the assumptions,
\[
 x_-,x_+\in X_a,
 \qquad
 \sigma([0,1])\cap X_a=\varnothing,
 \qquad
 \rho([0,1])\subset X_b.
\]
Consequently,
\[
 \{\gamma\in\Gamma(x_-,x_+):
   \gamma([0,1])\subset X_a\}=\varnothing,
 \qquad
 \rho([0,1])\subset X_b.
\]
Theorem~\ref{thm:boundary-regular-typeOY} applies.
\end{proof}

In the setting of
Corollary~\ref{cor:boundary-regular-path-separator}, let
\(C_-,C_+\in\pi_0(X_a)\) be the components containing \(x_-\) and
\(x_+\), respectively.

\begin{figure}[H]
  \centering
  \begin{tikzpicture}[
  scale=0.95,
  line cap=round,
  line join=round,
  gate/.style={circle,fill=black,inner sep=2.0pt},
  low/.style={draw=black,fill=black!7,line width=0.8pt},
  separator/.style={
    draw=black,line width=1.15pt,dash pattern=on 5pt off 2.7pt},
  path/.style={draw=black,line width=1.5pt},
  clear label/.style={
    fill=white,fill opacity=0.94,text opacity=1,inner sep=2.2pt,
    rounded corners=1.5pt},
  legend text/.style={}
]

\draw[line width=1.05pt]
  (-4.3,-2.5) rectangle (4.3,2.5);
\node[clear label,anchor=north east] at (4.05,2.28) {$N$};

\draw[low]
  plot[smooth cycle,tension=0.78] coordinates
  {(-2.50,-2.18) (-3.00,-1.35) (-2.00,-0.62) (-0.50,-0.52)
   (1.10,-0.88) (1.90,-1.62) (1.17,-2.20) (-0.70,-2.32)};
\draw[low]
  plot[smooth cycle,tension=0.78] coordinates
  {(-2.60,1.32) (-1.80,0.64) (-0.30,0.57) (1.13,0.92)
   (2.05,1.72) (1.47,2.22) (-0.40,2.32) (-2.10,2.10)};
\node at (-1.43,-1.46) {$C_-$};
\node at (-1.43,1.52) {$C_+$};

\coordinate (qm) at (-4.3,-0.15);
\coordinate (qone) at (-2.85,0.16);
\coordinate (qtwo) at (-1.45,-0.12);
\coordinate (qthree) at (0,0.13);
\coordinate (qfour) at (1.45,-0.10);
\coordinate (qfive) at (2.85,0.16);
\coordinate (qp) at (4.3,-0.12);
\draw[separator]
  (qm) -- (qone) -- (qtwo) -- (qthree) --
  (qfour) -- (qfive) -- (qp);
\node[clear label,anchor=south west] (separator label)
  at (-3.92,0.34) {$\sigma([0,1])$};
\draw[line width=0.5pt]
  (separator label.south) -- (-3.12,0.10);

\coordinate (pm) at (-0.70,-1.78);
\coordinate (pp) at (-0.35,1.82);
\draw[path]
  (pm) -- (0.05,-1.40) -- (0.53,-0.76) --
  (1.17,-0.24) -- (0.89,0.43) -- (0.30,1.08) -- (pp);
\node[clear label,anchor=west] (path label)
  at (1.72,0.68) {$\rho([0,1])$};
\draw[line width=0.5pt] (path label.west) -- (1.01,0.31);

\node[gate] at (qm) {};
\node[gate] at (qp) {};
\node[gate] at (pm) {};
\node[gate] at (pp) {};

\node[clear label,anchor=east] at ([xshift=-7pt]pm) {$x_-$};
\node[clear label,anchor=east] at ([xshift=-7pt]pp) {$x_+$};

\node[gate,inner sep=1.5pt] at (-3.72,-2.88) {};
\node[legend text,anchor=west] at (-3.52,-2.88)
  {$f(x_\pm)<a$};

\draw[separator,line width=0.85pt] (-0.76,-2.88) -- (-0.19,-2.88);
\node[legend text,anchor=west] at (-0.03,-2.88)
  {$\inf_{\sigma([0,1])} f>a$};

\draw[path,line width=1.05pt] (-0.76,-3.22) -- (-0.19,-3.22);
\node[legend text,anchor=west] at (-0.03,-3.22)
  {$\sup_{\rho([0,1])} f<b$};
\end{tikzpicture}
  \caption{The images \(\rho([0,1])\) and \(\sigma([0,1])\) of the
  piecewise affine maps in
  Corollary~\ref{cor:boundary-regular-path-separator}.}
  \label{fig:path-separator-certificate}
\end{figure}
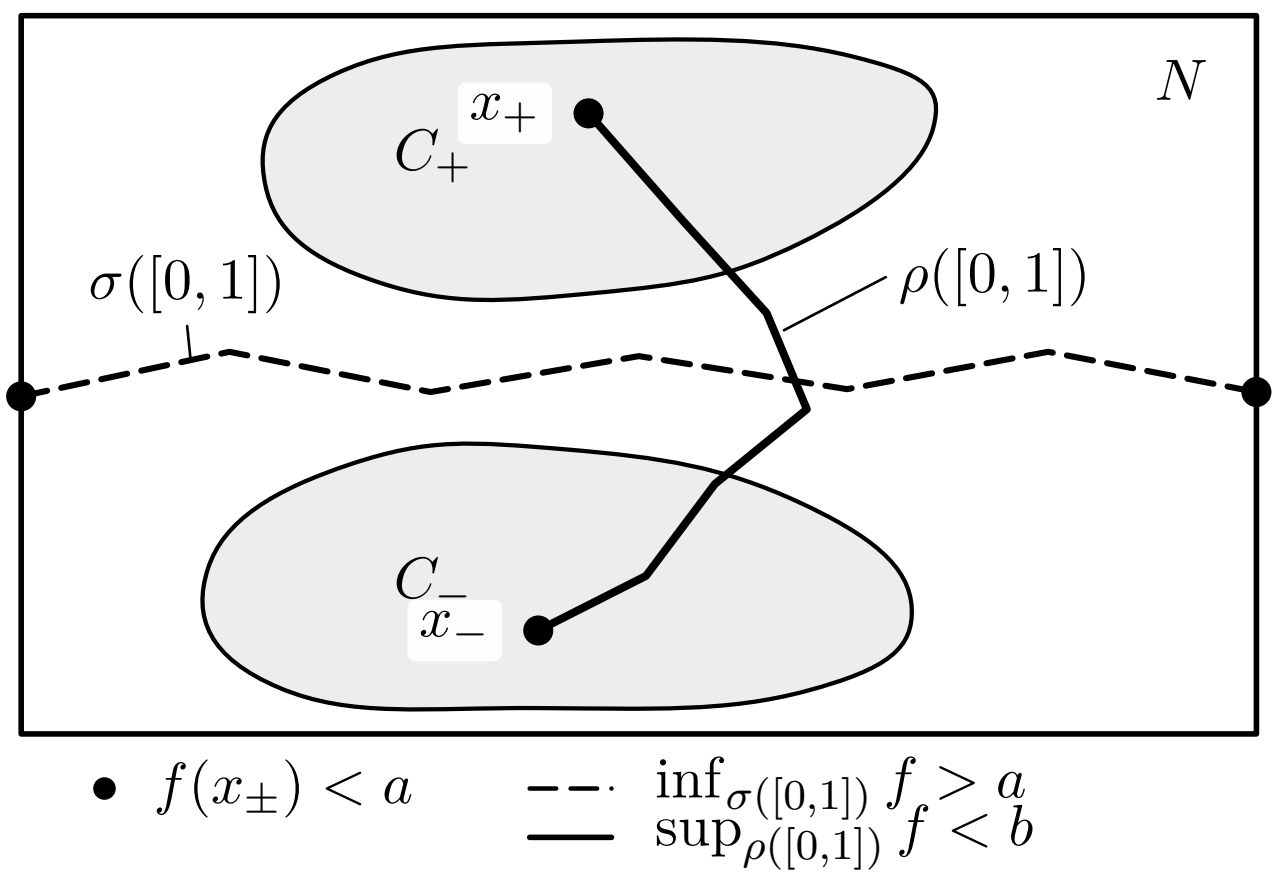

For \(E\in\mathcal E(N)\), let \(\mathscr Q_E\) be a finite box cover
of \(\overline E\).  For \(Q\in\mathscr Q_E\), let \([f]_Q\) and
\([D_{\tau_E}f]_Q\) be outward-rounded interval enclosures.
In particular, for any function $g:Q\to\R$, the interval $[g]_Q$ is taken to be closed, with rational endpoints, and containing $\{g(x):x\in Q\}$.
Condition
\eqref{eq:boundary-regular-edges} holds if, for every
\(Q\in\mathscr Q_E\),
\[
 \sup[f]_Q<a
 \quad\text{or}\quad
 b<\inf[f]_Q
 \quad\text{or}\quad
 \sup[D_{\tau_E}f]_Q<0
 \quad\text{or}\quad
 0<\inf[D_{\tau_E}f]_Q.
\]
Condition~\eqref{eq:boundary-regular-vertices} follows if, for every
\(v\in\mathcal V(N)\),
\[
 \sup[f]_{\{v\}}<a
 \quad\text{or}\quad
 b<\inf[f]_{\{v\}}.
\]

\begin{remark}
Alternative~\textup{(ii)} of Lemma~\ref{lem:closed-sublevel-merger}
cannot be omitted.  For
\(N=(-2,2)\times(-1,1)\) and \(f(x,y)=-x^2\), the two components of
\(X_0\) are contained in the single component \(Y_0=\overline N\), whereas
the level set \(f^{-1}(0)\cap\overline N\) is a segment and contains
neither a Type~O nor a Type~Y configuration.  Each endpoint \(q\)
lies in an edge \(E\in\mathcal E(N)\) and satisfies
\(D_{\tau_E}f(q)=0\).
\end{remark}

\subsection{\textcolor{black}{Part 2: Certification of the conditions in Corollary~\ref{cor:boundary-regular-path-separator}}}

In this subsection, we will apply Corollary~\ref{cor:boundary-regular-path-separator} to the function
\[
 f_{41}:=\frac{\lambda_4}{\lambda_1}
\]
in order to prove Theorem~\ref{thm:14 O or Y}.

The sets \(N,P,S\) and the levels \(a<b\) are specified below.  The
conditions of the corollary are verified by interval finite element
enclosures of \(f_{41}\) and its tangential derivatives.
All terminating decimals below are interpreted as exact decimal
rationals.  Set
\[
 p_0:=(0.78536,0.31506),\quad
 e_+:=(0.98258,-0.18584),\quad
e_-:=(0.18584,0.98258),
\]
and define
\[
\begin{aligned}
 N&:=\{p_0+\kappa e_++\zeta e_-:|\kappa|<0.12,\ |\zeta|<0.09\},\\
 S&:=\{p_0+\kappa e_+:|\kappa|\le0.12\},\qquad 
 P:=\{p_0+\zeta e_-:|\zeta|\le0.085\},\\
 x_\pm&:= p_0\pm 0.085 e_-,\qquad 
 a:=2.968,\qquad b:=3.000.
\end{aligned}
\]
$N$ is a rotated rectangle with center at $p_0$ . Exact rational arithmetic gives \(\overline N\subset\mathring\Omega\).
Moreover, the segment \(S\) joins the two opposite edges \(\kappa=\pm0.12\) and
separates \(x_-\) from \(x_+\) in \(\overline N\).
On the bottom, right, top, and left open edges of \(N\), respectively,
fix the counterclockwise tangent vectors
\[
 \tau_E=e_+,\qquad e_-,\qquad -e_+,\qquad -e_-.
\]

\begin{figure}[H]
  \centering
  \includegraphics[width=0.74\linewidth]
    {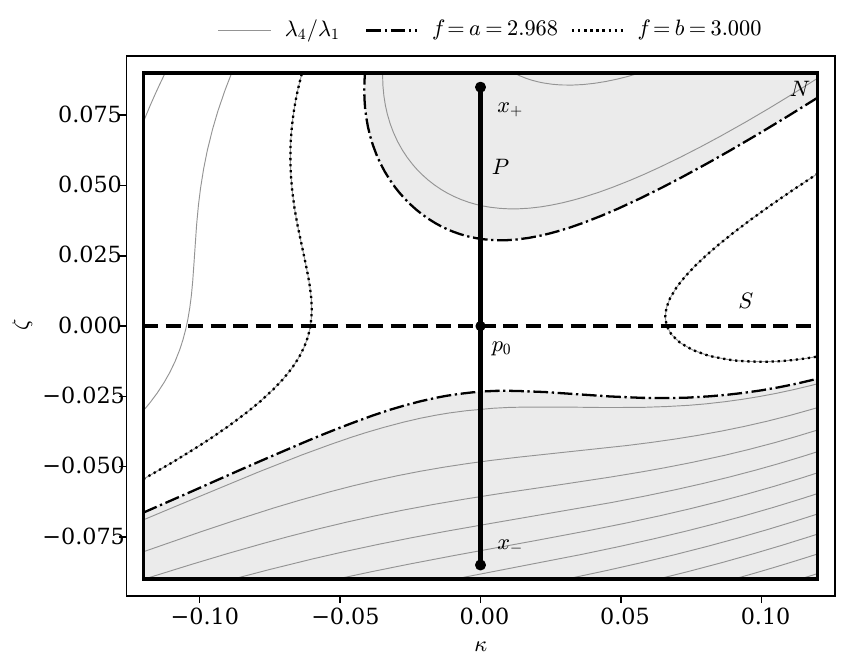}
  \caption{Numerical contours of \(f_{41}\) and the sets used in the
  certificate in the $(\kappa,\zeta)$ coordinates.}
  \label{fig:lambda41-certificate}
\end{figure}

Figure~\ref{fig:lambda41-certificate} shows \(N\), \(P\), \(S\), and the
contours of \(f_{41}\).

Since \(\lambda_1\) is simple, \(f_{41}\) is real analytic on every open set on which
\(\lambda_4\) is simple (see Lemma~\ref{lem:analyticity near simple eigenvalues} in Appendix~\ref{app:Lipschitz}).

For the values of \(f_{41}\) and its tangential derivatives, let
\(\xi=(\alpha,\beta)\in\R^2\)
and set
\begin{equation}\label{P_xi(p)} P_\xi(p):=\frac1t
 \begin{pmatrix}
 0&-\alpha\\
 -\alpha&-2\beta
 \end{pmatrix},
 \qquad p=(s,t).
\end{equation}

\begin{lemma}[Hadamard formula]
\label{lem:shape-derivative-log}
Let \(p\in\mathring\Omega\), \(\xi\in\R^2\), and suppose that
\(\lambda_n(p)\) is simple.  Let \(u_n\) be an
\(L^2(\Tri^p)\)-normalized eigenfunction  corresponding to \(\lambda_n(p)\). Then, we have
\[
 D_\xi\log\lambda_n(p):=\nabla \log\lambda_n(p)\cdot \xi
 =
 \frac{(P_\xi(p)\nabla u_n,\nabla u_n)_{L^2(\Tri^p)}}
 {\lambda_n(p)}.
\]
\end{lemma}

\begin{proof}
Hadamard's variational formula
\cite[Theorem~1, p.~1093]{suzuki-tsuchiya-2024-hadamard-eigenvalues},
applied to the affine deformation
\(\Tri^p\to\Tri^{p+\tau \xi}\), gives
\[
 D_\xi\lambda_n(p)
 =
 (P_\xi(p)\nabla u_n,\nabla u_n)_{L^2(\Tri^p)}.
\]
Division by \(\lambda_n(p)\) proves the formula; see also
\cite[Theorem~3.5]{endo2023shape} and
\cite[Remark~2 and Lemma~3.1, pp.~1023--1024]{endo2026secondII}.
\end{proof}

\begin{remark}\label{rem:whylog}
\textcolor{black}{
From \(f_{41}>0\), it follows that
\[
\operatorname{sgn}(D_\xi f_{41})
=
\operatorname{sgn}(D_\xi\log f_{41}).
\]
We have
\begin{equation}\label{eq:log-f41-quotient-identity}
D_\xi\log f_{41}
=
\frac{D_\xi\lambda_4}{\lambda_4}
-
\frac{D_\xi\lambda_1}{\lambda_1}.
\end{equation}
Using \eqref{eq:residual-log-f41} to enclose the left-hand side of
\eqref{eq:log-f41-quotient-identity} directly can give a narrower interval
than evaluating its right-hand side after separately enclosing
\(\lambda_4\), \(D_\xi\lambda_4\), \(\lambda_1\), and \(D_\xi\lambda_1\).
}
\end{remark}

\medskip

\textcolor{black}{For the residual enclosure below, fix \(p=(s,t)\in\mathring\Omega\), \(n\in\N\), and a trial function \(w\in H_0^1(\Tri^p)\) with \(\|w\|_{L^2(\Tri^p)}=1\).}  For \(\sigma>0\), define
\begin{equation}\label{R_p(w sigma)}
\mathcal R_p(w,\sigma):=
\sup_{v\in H_0^1(\Tri^p)\setminus\{0\}}
\frac{\left|
(\nabla w,\nabla v)_{L^2(\Tri^p)}
-\sigma(w,v)_{L^2(\Tri^p)}
\right|}{\|\nabla v\|_{L^2(\Tri^p)}}
\end{equation}
\textcolor{black}{\(\mathcal R_p(w,\sigma)\) is the dual norm of the residual when \(H_0^1(\Tri^p)\) is equipped with the norm \(\|\nabla\cdot\|_{L^2(\Tri^p)}\).} For \(\varepsilon,\gamma>0\), set
\[
\Gamma_{n,p}(\sigma):=
 \inf_{\ell\in\N\setminus\{n\}}
 \left|1-\frac{\sigma}{\lambda_\ell(p)}\right|,
\qquad
\delta:=
\frac{\varepsilon}
{\gamma\|\nabla w\|_{L^2(\Tri^p)}}.
\]
If \(\delta<1\), also set
\[
 d:=
 \frac{\varepsilon}
 {\|\nabla w\|_{L^2(\Tri^p)}\sqrt{1-\delta^2}}.
\]

\begin{lemma}[Residual enclosure]\label{lem:residual-value-derivative}
Suppose that \(\lambda_n(p)\) is simple and
\[
\mathcal R_p(w,\sigma)\le\varepsilon,
\qquad
\gamma\le\Gamma_{n,p}(\sigma).
\]
If \(\delta<1\) and \(d<1\), then
\begin{equation}\label{eq:residual-eigenvalue-enclosure}
 \frac{\sigma}{1+d}
 \le\lambda_n(p)\le
 \frac{\sigma}{1-d}.
\end{equation}
Furthermore, for every \(\xi\in\R^2\),
\begin{equation}\label{eq:residual-log-derivative}
\left|
D_\xi\log\lambda_n(p)
-
\frac{(P_\xi(p)\nabla w,\nabla w)_{L^2(\Tri^p)}}
{\|\nabla w\|_{L^2(\Tri^p)}^2}
\right|
\le\frac{2|\xi|}{t}\,\delta.
\end{equation}
\end{lemma}

\begin{proof}
{\color{black}
Choose an \(L^2(\Tri^p)\)-orthonormal basis \((u_\ell)_{\ell\ge1}\) of Dirichlet eigenfunctions, with \(u_\ell\) corresponding to \(\lambda_\ell(p)\). Set \(c_\ell:=(w,u_\ell)_{L^2(\Tri^p)}\). Then
\[
 w=\sum_{\ell\ge1}c_\ell u_\ell,
\]
where the series converges in \(H_0^1(\Tri^p)\).
}
The functions \((u_\ell/\sqrt{\lambda_\ell(p)})_{\ell\ge1}\) form an orthonormal
basis for the energy inner product \((\nabla\cdot,\nabla\cdot)_{L^2(\Tri^p)}\).
Applying Parseval's identity to \(w\) and the residual in \eqref{R_p(w sigma)} gives
\begin{equation}\label{eq:residual-expansion}
\begin{aligned}
 \|\nabla w\|_{L^2(\Tri^p)}^2
 &=\sum_{\ell\ge1}\lambda_\ell(p)|c_\ell|^2,\\
 \mathcal R_p(w,\sigma)^2
 &=\sum_{\ell\ge1}\lambda_\ell(p)
 \left|1-\frac{\sigma}{\lambda_\ell(p)}\right|^2
 |c_\ell|^2.
\end{aligned}
\end{equation}
By the definition of \(\Gamma_{n,p}(\sigma)\), since \(\Gamma_{n,p}(\sigma)\ge\gamma\),
\[
 \left|1-\frac{\sigma}{\lambda_\ell(p)}\right|
 \ge\Gamma_{n,p}(\sigma)\ge\gamma
 \qquad(\ell\ne n).
\]
Hence \eqref{eq:residual-expansion} implies
\begin{equation}\label{eq:residual-component-bounds}
\begin{aligned}
 \sum_{\ell\ne n}\lambda_\ell(p)|c_\ell|^2
 &\le
 \frac{\mathcal R_p(w,\sigma)^2}{\gamma^2}
 \le
 \|\nabla w\|_{L^2(\Tri^p)}^2\delta^2,\\
 \lambda_n(p)|c_n|^2
 &=
 \|\nabla w\|_{L^2(\Tri^p)}^2
 -
 \sum_{\ell\ne n}\lambda_\ell(p)|c_\ell|^2\\
 &\ge
 \|\nabla w\|_{L^2(\Tri^p)}^2(1-\delta^2).
\end{aligned}
\end{equation}
Since \(\delta<1\), we have \(c_n\ne0\).  The \(\ell=n\) term in
\eqref{eq:residual-expansion} and
\eqref{eq:residual-component-bounds} yield
\[
 \left|1-\frac{\sigma}{\lambda_n(p)}\right|
 \le
 \frac{\varepsilon}{\sqrt{\lambda_n(p)}\,|c_n|}
 \le
 \frac{\varepsilon}
 {\|\nabla w\|_{L^2(\Tri^p)}\sqrt{1-\delta^2}}
 =d<1.
\]
Since \(\sigma,\lambda_n(p)>0\), this proves
\eqref{eq:residual-eigenvalue-enclosure}.

\textcolor{black}{Set}
\[
 U:=
 \frac{\nabla u_n}{\sqrt{\lambda_n(p)}},
 \qquad
 W:=
 \frac{\nabla w}{\|\nabla w\|_{L^2(\Tri^p)}}.
\]
Then
\[
 \|U\|_{L^2(\Tri^p)}
 =
 \|W\|_{L^2(\Tri^p)}
 =1,
\]
and \eqref{eq:residual-component-bounds} gives
\[
 1-(U,W)_{L^2(\Tri^p)}^2
 =
 \frac{\sum_{\ell\ne n}\lambda_\ell(p)|c_\ell|^2}
 {\|\nabla w\|_{L^2(\Tri^p)}^2}
 \le\delta^2.
\]
For \(\xi=(\alpha,\beta)\), it follows from \eqref{P_xi(p)} that
\[
 A_\xi:=P_\xi(p)+\frac{\beta}{t}I
\]
is symmetric and satisfies
\[
 A_\xi^2=\frac{|\xi|^2}{t^2}I,
 \qquad
 \|A_\xi\|_2=\frac{|\xi|}{t}.
\]
 {\color{black}
By Lemma~\ref{lem:shape-derivative-log},
\[
\begin{aligned}
&\left|
D_\xi\log\lambda_n(p)
-\frac{(P_\xi(p)\nabla w,\nabla w)_{L^2(\Tri^p)}}
{\|\nabla w\|_{L^2(\Tri^p)}^2}
\right|\\
&\quad=
\Biggl|
\Biggl(
A_\xi\Biggl(
\frac{\nabla u_n}{\sqrt{\lambda_n(p)}}
+\frac{\nabla w}{\|\nabla w\|_{L^2(\Tri^p)}}
\Biggr),
\frac{\nabla u_n}{\sqrt{\lambda_n(p)}}
-\frac{\nabla w}{\|\nabla w\|_{L^2(\Tri^p)}}
\Biggr)_{L^2(\Tri^p)}
\Biggr|\\
&\quad\le
2\|A_\xi\|_2
\sqrt{1-
\frac{(\nabla u_n,\nabla w)_{L^2(\Tri^p)}^2}
{\lambda_n(p)\|\nabla w\|_{L^2(\Tri^p)}^2}}\\
&\quad\le\frac{2|\xi|}{t}\,\delta.
\end{aligned}
\]
}
This proves \eqref{eq:residual-log-derivative}.
\end{proof}

For \(n=1,4\), Lemma~\ref{lem:residual-value-derivative} yields
\begin{equation}\label{eq:residual-log-f41}
\left|
D_\xi\log f_{41}
-
\left(
\frac{(P_\xi\nabla w_4,\nabla w_4)_{L^2(\Tri^p)}}
{\|\nabla w_4\|_{L^2(\Tri^p)}^2}
-
\frac{(P_\xi\nabla w_1,\nabla w_1)_{L^2(\Tri^p)}}
{\|\nabla w_1\|_{L^2(\Tri^p)}^2}
\right)
\right|
\le
\frac{2|\xi|}{t}(\delta_1+\delta_4).
\end{equation}
{\color{black}
{\color{black}
We use the verified eigenvalue bounds in Lemma~\ref{lem:cr-cg-eigenvalue-bounds}
to verify \(0<\gamma\le\Gamma_{n,p}(\sigma)\), the spectral-separation condition
required in Lemma~\ref{lem:residual-value-derivative}. For methods to obtain verified eigenvalue bounds on polygons, see~\cite{liu2013verified,liu2015framework}.

}

We first introduce the finite element spaces used to obtain the eigenvalue bounds. Fix \(p\in\mathring\Omega\). Let \((\Tri^p)^h\) be a finite conforming triangulation of \(\Tri^p\) into nondegenerate closed triangles. Any two distinct triangles are disjoint or intersect in a common vertex or a common edge.
}  Set
\[
h:=\max_{K\in(\Tri^p)^h}\operatorname{diam}K.
\]

For \(k\ge0\), let \(\mathbb P_k(K)\) denote the space of polynomials of 
degree at most \(k\) on \(K\).  \textcolor{black}{The continuous Galerkin (CG) and Crouzeix--Raviart (CR) finite element spaces are defined by}
\[
\begin{aligned}
 V_h^{\rm CG}(\Tri^p)
 &:=
 \left\{v_h\in C(\overline{\Tri^p}):
 v_h|_K\in\mathbb P_2(K)
 \quad(K\in(\Tri^p)^h)\right\},\\
 V_h^{\rm CR}(\Tri^p)
 &:=
 \left\{v_h\in L^2(\Tri^p):
 \begin{array}{l}
 v_h|_K\in\mathbb P_1(K)\quad(K\in(\Tri^p)^h),\\
 v_h|_K(m_e)=v_h|_{K'}(m_e)
 \quad\text{if \(e=K\cap K'\) is an interior edge}
 \end{array}
 \right\},
\end{aligned}
\]
where \(m_e\) is the midpoint of the edge \(e\).  Set
\[
\begin{aligned}
 V_{h,0}^{\rm CG}(\Tri^p)&:=
 H_0^1(\Tri^p)\cap V_h^{\rm CG}(\Tri^p),\\
 V_{h,0}^{\rm CR}(\Tri^p)&:=
 \left\{v_h\in V_h^{\rm CR}(\Tri^p):
 \int_e v_h\,\dd s=0
 \quad\text{for every boundary edge \(e\) of \((\Tri^p)^h\)}\right\}.
\end{aligned}
\]
For
\(v_h\in V_h^{\rm CG}(\Tri^p)\cup V_h^{\rm CR}(\Tri^p)\), \textcolor{black}{define the piecewise gradient \(\nabla_hv_h\) by}
\[
 (\nabla_hv_h)|_K:=\nabla(v_h|_K)
 \qquad\bigl(K\in(\Tri^p)^h\bigr).
\]
For \(v,w\in L^2(\Tri^p)\) and \(z,y\in L^2(\Tri^p)^2\), set
\[
 (v,w)_{L^2(\Tri^p)}:=\int_{\Tri^p}vw\,\dd x,
 \qquad
 (z,y)_{L^2(\Tri^p)}:=\int_{\Tri^p}z\cdot y\,\dd x.
\]
Set
\[
 N_1:=\dim V_{h,0}^{\rm CG}(\Tri^p),
 \qquad
 N_2:=\dim V_{h,0}^{\rm CR}(\Tri^p).
\]
For \({\rm X}\in\{{\rm CG},{\rm CR}\}\), find
\[
 (\lambda_h,u_h)\in
 \mathbb R\times
 \bigl(V_{h,0}^{\rm X}(\Tri^p)\setminus\{0\}\bigr)
\]
such that
{\color{black}
\begin{equation}\label{eq:cg-cr-eigenproblem}
 (\nabla_hu_h,\nabla_hv_h)_{L^2(\Tri^p)}
 =
 \lambda_h(u_h,v_h)_{L^2(\Tri^p)}
 \qquad\text{for all }v_h\in V_{h,0}^{\rm X}(\Tri^p).
\end{equation}
}

\textcolor{black}{We denote by}
\[
\begin{aligned}
0<\lambda^{\rm CG}_{1,h}(\Tri^p)&\le\cdots\le
\lambda^{\rm CG}_{N_1,h}(\Tri^p),\\
0<\lambda^{\rm CR}_{1,h}(\Tri^p)&\le\cdots\le
\lambda^{\rm CR}_{N_2,h}(\Tri^p)
\end{aligned}
\]
\textcolor{black}{the eigenvalues of problem~\eqref{eq:cg-cr-eigenproblem} for \({\rm X}={\rm CG}\) and \({\rm X}={\rm CR}\), respectively, counted with multiplicity.}

\textcolor{black}{Using the discrete eigenvalues of problem~\eqref{eq:cg-cr-eigenproblem}, we obtain the following lower and upper bounds for the Dirichlet eigenvalues.}

\begin{lemma}
\label{lem:cr-cg-eigenvalue-bounds}
For \(1\le n\le\min\{N_1,N_2\}\), the Dirichlet eigenvalue
\(\lambda_n(p)\) satisfies
\[
 \frac{\lambda^{\rm CR}_{n,h}(\Tri^p)}
 {1+(0.1893h)^2\lambda^{\rm CR}_{n,h}(\Tri^p)}
 \le\lambda_n(p)\le\lambda^{\rm CG}_{n,h}(\Tri^p).
\]
\end{lemma}

\begin{proof}
\textcolor{black}{The lower bound follows from \cite[Theorem~2.1, p.~343]{liu2015framework} with \(C_h=0.1893h\); see also \cite[Lemma~2.1, p.~753]{endo2023shape}. The min--max principle and \(V_{h,0}^{\rm CG}(\Tri^p)\subset H_0^1(\Tri^p)\) give the upper bound.}
\end{proof}

We use \texttt{veigs}~\cite{liu2025veigs} and
INTLAB~\cite{rump1999intlab} for verified eigenvalue computations.

\begingroup
\setlength{\abovedisplayskip}{6pt}
\setlength{\belowdisplayskip}{6pt}
\setlength{\abovedisplayshortskip}{3pt}
\setlength{\belowdisplayshortskip}{3pt}
\setlength{\jot}{2pt}

We now extend these bounds to the parameter segment defined in \eqref{eq:parameter-segment}.
Trial functions and fluxes are interpolated between the endpoints,
and the resulting expressions are bounded using their polynomial
structure.

Fix distinct \(p^{(0)},p^{(1)}\in\mathring\Omega\), and set
\begin{equation}\label{eq:parameter-segment}
 p(\theta):=(1-\theta)p^{(0)}+\theta p^{(1)}~~(\in \mathring\Omega)
 \qquad(0\le\theta\le1).
\end{equation}
Writing \(p(\theta)=(s(\theta),t(\theta))\), set
\[
 \widehat p:=p(1/2),\qquad
 \widehat t:=t(1/2),\qquad
 \widehat\Tri:=\Tri^{\widehat p},
\]
and fix a triangulation \(\widehat{\mathcal T}_h\) of
\(\widehat\Tri\).  Define
\begin{equation}\label{eq:segment-affine-map}
\begin{gathered}
 \Phi_\theta:\widehat\Tri\longrightarrow\Tri^{p(\theta)},
 \qquad
 \Phi_\theta(x):=S_{\widehat p,p(\theta)}x,\qquad
 (\Tri^{p(\theta)})^h
 :=\{\Phi_\theta(K):K\in\widehat{\mathcal T}_h\}.
\end{gathered}
\end{equation}
By \eqref{eq:def-S}, \(D\Phi_\theta\) is independent of \(x\), and its
entries and determinant are polynomials in \(\theta\) of degree at most
one.

For \(r\in\{0,1\}\), set
\begin{equation}\label{eq:cubic-fe-space}
 V_{h,0}^{(3)}(\Tri^{p^{(r)}})
 :=H_0^1(\Tri^{p^{(r)}})\cap
 \left\{v_h\in C(\overline{\Tri^{p^{(r)}}}):
 v_h|_K\in\mathbb P_3(K)
 \quad\text{for all }K\in(\Tri^{p^{(r)}})^h\right\}.
\end{equation}
\textcolor{black}{The subscript \(h\) denotes finite element data.}

For \((n,r)\in\{1,4\}\times\{0,1\}\), let
\((\mu_{n,h,r},w_{n,h,r}^{\mathrm{raw}})\) approximate the \(n\)-th discrete eigenpair of the following eigenvalue problem: find $(\mu_h,w_h^{\mathrm{raw}})
 \in\mathbb R\times
 \bigl(V_{h,0}^{(3)}(\Tri^{p^{(r)}})\setminus\{0\}\bigr)$ such that
\begin{equation}\label{eq:cubic-endpoint-eigenproblem}
 \begin{gathered}
 (\nabla w_h^{\mathrm{raw}},\nabla v_h)_{L^2(\Tri^{p^{(r)}})}
 =\mu_h(w_h^{\mathrm{raw}},v_h)_{L^2(\Tri^{p^{(r)}})}
 \qquad
 \text{for all }v_h\in V_{h,0}^{(3)}(\Tri^{p^{(r)}}),
 \end{gathered}
\end{equation}
where the eigenvalues are counted with multiplicity.
The signs of $w_{n,h,0}^{\mathrm{raw}},w_{n,h,1}^{\mathrm{raw}}$ are chosen so that
\[
  (w_{n,h,0}^{\mathrm{raw}}\circ\Phi_0,\,
   w_{n,h,1}^{\mathrm{raw}}\circ\Phi_1)_{L^2(\widehat\Tri)}>0,
  \qquad n\in\{1,4\}.
\]
For a quantity \(X\in \mathbb{R}\) evaluated by interval arithmetic, let \([X]\)
denote its outward-rounded interval enclosure.  For
\(J=[\underline J,\overline J]\), set
\(\operatorname{mid}J=(\underline J+\overline J)/2\), and compute
\begin{equation}\label{eq:endpoint-normalization-shift}
 w_{n,h,r}\approx
 \frac{w_{n,h,r}^{\mathrm{raw}}}
 {\sqrt{\operatorname{mid}\!\left[
 \|w_{n,h,r}^{\mathrm{raw}}\|_{L^2(\Tri^{p^{(r)}})}^2
 \right]}},
 \qquad
 \sigma_{n,h,r}\approx
 \operatorname{mid}\!\left[
 \frac{\|\nabla w_{n,h,r}\|_{L^2(\Tri^{p^{(r)}})}^2}
 {\|w_{n,h,r}\|_{L^2(\Tri^{p^{(r)}})}^2}
 \right].
\end{equation}

{\color{black}
To construct an auxiliary flux for the residual bound in Lemma~\ref{lem:flux-residual-bound}, we approximate the solution of
\[
\begin{cases}
q=\nabla y,\qquad -\operatorname{div}q=w_{n,h,r} & \text{in }\Tri^{p^{(r)}},\\
y=0 & \text{on }\partial\Tri^{p^{(r)}}
\end{cases}
\]
using mixed finite elements.
We use Raviart--Thomas (RT) and discontinuous Galerkin (DG) spaces for the gradient and the solution, respectively.
}

Define
\begin{equation}\label{eq:rt-dg-spaces}
\begin{aligned}
 H(\operatorname{div};D)
 &:=
 \{z\in L^2(D)^2:\operatorname{div}z\in L^2(D)\},\\
 \mathrm{RT}_3(K)
 &:=
 \{\boldsymbol q+\boldsymbol x\varrho:
 \boldsymbol q\in\mathbb P_3(K)^2,\
 \varrho\in\mathbb P_3(K)\},
 \qquad
 \boldsymbol x=(x_1,x_2)^{\mathsf T},\\
 \mathrm{RT}_h^r
 &:=
 \{z_h\in H(\operatorname{div};\Tri^{p^{(r)}}):
 z_h|_K\in\mathrm{RT}_3(K)
 \quad\text{for all }K\in(\Tri^{p^{(r)}})^h\},\\
 \mathrm{DG}_h^r
 &:=
 \{\chi_h\in L^2(\Tri^{p^{(r)}}):
 \chi_h|_K\in\mathbb P_3(K)
 \quad\text{for all }K\in(\Tri^{p^{(r)}})^h\}
 =\operatorname{div}\mathrm{RT}_h^r.
\end{aligned}
\end{equation}
\textcolor{black}{Since \(w_{n,h,r}\in\mathrm{DG}_h^r=\operatorname{div}\mathrm{RT}_h^r\), the divergence constraint in \eqref{eq:discrete-flux-problem} can be satisfied in exact arithmetic.}

Compute
\((q_{n,h,r},y_{n,h,r})\in\mathrm{RT}_h^r\times\mathrm{DG}_h^r\) by approximately solving
\begin{equation}\label{eq:discrete-flux-problem}
\begin{aligned}
 (q_{n,h,r},z)_{L^2(\Tri^{p^{(r)}})}
 +(\operatorname{div}z,y_{n,h,r})_{L^2(\Tri^{p^{(r)}})}
 &=0
 &&\text{for all } z\in\mathrm{RT}_h^r,\\
 (\operatorname{div}q_{n,h,r},\chi)_{L^2(\Tri^{p^{(r)}})}
 &=-(w_{n,h,r},\chi)_{L^2(\Tri^{p^{(r)}})}
 &&\text{for all } \chi\in\mathrm{DG}_h^r.
\end{aligned}
\end{equation}
Indeed, since \(\operatorname{div}\mathrm{RT}_h^r=\mathrm{DG}_h^r\), the homogeneous system associated with \eqref{eq:discrete-flux-problem} has only the zero solution. As the trial and test spaces have the same finite dimension, \eqref{eq:discrete-flux-problem} is uniquely solvable in exact arithmetic.

{\color{black}
For a flux \(z\in H(\operatorname{div};\Tri^{p(\theta)})\), define its transfer to the reference triangle \(\widehat\Tri\) by
}
\[
\mathcal P_\theta z:=J_\theta A_\theta^{-1}(z\circ\Phi_\theta),
\qquad A_\theta:=D\Phi_\theta,\quad J_\theta:=\det A_\theta>0.
\]
\textcolor{black}{For \(n\in\{1,4\}\), we define the interpolated trial functions \(\widetilde w_{n,h}(\theta)\) and fluxes \(\widetilde q_{n,h}(\theta)\) on \(\Tri^{p(\theta)}\) with the shifts \(\widetilde\sigma_{n,h}(\theta)\) by the following identities.}

\begin{equation}\label{eq:segment-interpolants}
\begin{aligned}
 \widetilde w_{n,h}(\theta)\circ\Phi_\theta
 &=(1-\theta)(w_{n,h,0}\circ\Phi_0)
   +\theta(w_{n,h,1}\circ\Phi_1),\\
 \mathcal P_\theta\widetilde q_{n,h}(\theta)
 &=(1-\theta)\mathcal P_0q_{n,h,0}
   +\theta\mathcal P_1q_{n,h,1},\\
 \widetilde\sigma_{n,h}(\theta)
 &=(1-\theta)\sigma_{n,h,0}+\theta\sigma_{n,h,1},\\
 \widetilde z_{n,h,0}(\theta)
 &=\widetilde\sigma_{n,h}(\theta)\widetilde q_{n,h}(\theta),\\
 \mathcal P_\theta\widetilde z_{n,h,1}(\theta)
 &=(1-\theta)\sigma_{n,h,0}\mathcal P_0q_{n,h,0}
   +\theta\sigma_{n,h,1}\mathcal P_1q_{n,h,1},
 \qquad n\in\{1,4\}.
\end{aligned}
\end{equation}
In particular, for \(\nu\in\{0,1\}\), we have
\[
 (\operatorname{div}\widetilde z_{n,h,\nu}(\theta))
 \circ\Phi_\theta
 =J_\theta^{-1}\operatorname{div}_{\widehat x}
 \bigl(\mathcal P_\theta\widetilde z_{n,h,\nu}(\theta)\bigr).
\]

With \(P_\xi\) as in \eqref{P_xi(p)}, set
\begin{equation}\label{eq:segment-residual-quantities}
\begin{aligned}
 m_n(\theta)
 &:=
 \|\widetilde w_{n,h}(\theta)\|_{L^2(\Tri^{p(\theta)})}^2,~~
 E_n(\theta)
 :=
 \|\nabla \widetilde w_{n,h}(\theta)\|_{L^2(\Tri^{p(\theta)})}^2,\\
 H_{n,\xi}(\theta)
 &:=
 (P_\xi(p(\theta))\nabla \widetilde w_{n,h}(\theta),
  \nabla \widetilde w_{n,h}(\theta))_{L^2(\Tri^{p(\theta)})}.
\end{aligned}
\end{equation}

We use the following elementary bound for the residual error along the segment.
\begin{lemma}\label{lem:flux-residual-bound}
Let \(p\in\mathring\Omega\), \(w\in H_0^1(\Tri^p)\) with
\(\|w\|_{L^2(\Tri^p)}=1\), \(\sigma>0\), and
\(z\in H(\operatorname{div};\Tri^p)\). Then
\[
 \mathcal R_p(w,\sigma)
 \le
 \|\nabla w-z\|_{L^2(\Tri^p)}
 +
 \frac{\|\operatorname{div}z+\sigma w\|_{L^2(\Tri^p)}}
 {\sqrt{\lambda_1(p)}}.
\]
\end{lemma}

\begin{proof}
For \(v\in H_0^1(\Tri^p)\), integration by parts, the Cauchy--Schwarz
inequality, and the Poincar\'e inequality give
\[
\begin{aligned}
 \left|(\nabla w,\nabla v)_{L^2(\Tri^p)}
 -\sigma(w,v)_{L^2(\Tri^p)}\right|
 &=
 \left|(\nabla w-z,\nabla v)_{L^2(\Tri^p)}
 -(\operatorname{div}z+\sigma w,v)_{L^2(\Tri^p)}\right|\\
 &\le
 \left(
 \|\nabla w-z\|_{L^2(\Tri^p)}
 +
 \frac{\|\operatorname{div}z+\sigma w\|_{L^2(\Tri^p)}}
 {\sqrt{\lambda_1(p)}}
 \right)
 \|\nabla v\|_{L^2(\Tri^p)}.
\end{aligned}
\]
The result follows from the definition of \(\mathcal R_p\).
\end{proof}

Define
\begin{equation}\label{eq:segment-residual-bound}
\begin{aligned}
 \varepsilon_n(\theta)
 &:=
 \frac1{\sqrt{m_n(\theta)}}
 \min_{\nu\in\{0,1\}}
 \Biggl\{
 \|\nabla \widetilde w_{n,h}(\theta)-\widetilde z_{n,h,\nu}(\theta)\|
 _{L^2(\Tri^{p(\theta)})}\\
 &\hspace{28mm}
 +\frac{
 \|\operatorname{div}\widetilde z_{n,h,\nu}(\theta)
 +\widetilde\sigma_{n,h}(\theta)\widetilde w_{n,h}(\theta)\|_{L^2(\Tri^{p(\theta)})}}
 {\sqrt{\lambda_1(p(\theta))}}
 \Biggr\}.
\end{aligned}
\end{equation}
Applying Lemma~\ref{lem:flux-residual-bound} with
\[
 p=p(\theta),\qquad
 w=\frac{\widetilde w_{n,h}(\theta)}{\sqrt{m_n(\theta)}},\qquad
 \sigma=\widetilde\sigma_{n,h}(\theta),\qquad
 z=\frac{\widetilde z_{n,h,\nu}(\theta)}{\sqrt{m_n(\theta)}},
\]
and taking the minimum over \(\nu\in\{0,1\}\), we obtain
\[
 \mathcal R_{p(\theta)}\!\left(
 \frac{\widetilde w_{n,h}(\theta)}{\sqrt{m_n(\theta)}},
 \widetilde\sigma_{n,h}(\theta)
 \right)
 \le\varepsilon_n(\theta),
 \qquad n\in\{1,4\}.
\]
For fixed \(\xi\in\mathbb R^2\), \(n\in\{1,4\}\), and
\(\nu\in\{0,1\}\), each expression inside \(\deg\) in
\eqref{eq:segment-polynomial-degrees} is a polynomial in \(\theta\),
and
\begin{equation}\label{eq:segment-polynomial-degrees}
\begin{gathered}
 \deg m_n\le3,\qquad
 \deg\!\bigl((\det D\Phi_\theta)E_n(\theta)\bigr)\le4,\qquad
 \deg\!\bigl((\det D\Phi_\theta)^2H_{n,\xi}(\theta)\bigr)\le4,\\[2pt]
 \deg\!\left(
 (\det D\Phi_\theta)
 \|\nabla \widetilde w_{n,h}(\theta)-\widetilde z_{n,h,\nu}(\theta)\|
 _{L^2(\Tri^{p(\theta)})}^2
 \right)\le6,\\[2pt]
 \deg\!\left(
 (\det D\Phi_\theta)
 \|\operatorname{div}\widetilde z_{n,h,\nu}(\theta)
 +\widetilde\sigma_{n,h}(\theta)\widetilde w_{n,h}(\theta)\|
 _{L^2(\Tri^{p(\theta)})}^2
 \right)\le6.
\end{gathered}
\end{equation}
For a polynomial \(G\) to which \(\deg\) is applied in
\eqref{eq:segment-polynomial-degrees} and
\(Q=p([\theta_-,\theta_+])\), define \(b_0,\ldots,b_6\) by
\[
 G\bigl(\theta_-+(\theta_+-\theta_-)\tau\bigr)
 =\sum_{j=0}^6 b_j\binom6j\tau^j(1-\tau)^{6-j}.
\]
The intervals \([b_j]\ni b_j\) are computed from
\(G(\theta_-+j(\theta_+-\theta_-)/6)\), \(0\le j\le6\), by a rational
change of basis. The nonnegativity and partition-of-unity property of the Bernstein basis give
\begin{equation}\label{eq:polynomial-segment-enclosure}
 G([\theta_-,\theta_+])\subset
 \left[
 \min_{0\le j\le6}\inf[b_j],
 \max_{0\le j\le6}\sup[b_j]
 \right].
\end{equation}
\endgroup

The following algorithm summarizes the validated enclosure procedure on each parameter segment.

\begin{algorithm}[H]
\caption{Validated enclosure on a parameter segment}
\label{alg:validated-segment-enclosure}
\footnotesize
\setlength{\abovedisplayskip}{1.8pt}
\setlength{\belowdisplayskip}{1.8pt}
\setlength{\abovedisplayshortskip}{0.8pt}
\setlength{\belowdisplayshortskip}{0.8pt}
\setlength{\jot}{0.8pt}
\Data{Endpoint data from
\eqref{eq:cubic-endpoint-eigenproblem}--\eqref{eq:discrete-flux-problem}
and cells \(Q=p([\theta_-,\theta_+])\).}
\Result{%
\([f_{41}]_Q\) for every \(Q\), and \([D_\xi\log f_{41}]_Q\) for the
boundary cells \(Q\) satisfying
\([f_{41}]_Q\cap[a,b]\ne\varnothing\).}
\Procedure{All arithmetic operations are performed with outward rounding.}
\For{each cell \(Q=p([\theta_-,\theta_+])\)}{
  For \(1\le\ell\le5\), compute
  \[
  [\lambda_\ell]_Q
  =[\underline\lambda_{\ell,Q},\overline\lambda_{\ell,Q}]
  \]
  by Lemmas~\ref{lem:cr-cg-eigenvalue-bounds}
  and~\ref{lem:eig-perturbation-first}\;
  \For{\(n\in\{1,4\}\)}{
    Use \eqref{eq:segment-interpolants}--
    \eqref{eq:polynomial-segment-enclosure} to obtain
    \[
    \begin{gathered}
    [\widetilde\sigma_{n,h}]_Q
    =[\underline\sigma_{n,Q},\overline\sigma_{n,Q}],
    \qquad
    [m_n]_Q
    =[\underline m_{n,Q},\overline m_{n,Q}],\\
    [E_n]_Q
    =[\underline E_{n,Q},\overline E_{n,Q}].
    \end{gathered}
    \]
    Require
    \[
     \underline\sigma_{n,Q}>0,\qquad
     \underline m_{n,Q}>0,\qquad
     \underline E_{n,Q}>0.
    \]
    Using \(\underline\lambda_{1,Q}\) in
    \eqref{eq:segment-residual-bound}, compute
    \[
     \varepsilon_n(\theta)\le\overline\varepsilon_{n,Q}
     \qquad(\theta\in[\theta_-,\theta_+]).
    \]
    Set
    {\color{black}
    \begin{equation}\label{eq:segment-spectral-separation}
    \underline\rho_{n,Q}:=
       \frac{\underline E_{n,Q}}{\overline m_{n,Q}},
    \qquad
    \underline\gamma_{n,Q}:=
    \begin{cases}
    1-\dfrac{\overline\sigma_{1,Q}}{\underline\lambda_{2,Q}},
       &n=1,\\[1.2ex]
    \min\!\left\{
    \dfrac{\underline\sigma_{4,Q}}{\overline\lambda_{3,Q}}-1,\
    1-\dfrac{\overline\sigma_{4,Q}}{\underline\lambda_{5,Q}}
    \right\},&n=4.
    \end{cases}
    \end{equation}
    }
    Require \(\underline\gamma_{n,Q}>0\), and set
    \[
    \overline\delta_{n,Q}:=
      \frac{\overline\varepsilon_{n,Q}}
       {\underline\gamma_{n,Q}\sqrt{\underline\rho_{n,Q}}}.
    \]
    Require \(\overline\delta_{n,Q}<1\), and set
    \[
    \overline d_{n,Q}:=
      \frac{\overline\varepsilon_{n,Q}}
       {\sqrt{\underline\rho_{n,Q}}
        \sqrt{1-\overline\delta_{n,Q}^{\,2}}}.
    \]
    Require \(\overline d_{n,Q}<1\)\;
    By Lemma~\ref{lem:residual-value-derivative}, set
    \[
    \Lambda_n(Q):=
    [\underline\lambda_{n,Q},\overline\lambda_{n,Q}]
    \cap
    \left[
    \frac{\underline\sigma_{n,Q}}{1+\overline d_{n,Q}},
    \frac{\overline\sigma_{n,Q}}{1-\overline d_{n,Q}}
    \right].
    \]
    Require
    \(\varnothing\ne\Lambda_n(Q)\subset(0,\infty)\)\;
  }
  Set
  \(\displaystyle [f_{41}]_Q:=\Lambda_4(Q)/\Lambda_1(Q)\)\;
  \If{\(Q\subset\partial N\) and
      \([f_{41}]_Q\cap[a,b]\ne\varnothing\)}{
    Use \eqref{eq:segment-polynomial-degrees} and
    \eqref{eq:polynomial-segment-enclosure} to obtain
    \([H_{n,\xi}]_Q\), and set
    \[
    [\mu_{n,\xi}]_Q:=\frac{[H_{n,\xi}]_Q}{[E_n]_Q}
    \qquad(n=1,4).
    \]
    With
    \[
    \eta_{\xi,Q}:=
    2\sup_{p=(s,t)\in Q}\frac{|\xi|}{t}
    \bigl(\overline\delta_{1,Q}+\overline\delta_{4,Q}\bigr),
    \]
    set, by \eqref{eq:residual-log-f41},
    \[
    [D_\xi\log f_{41}]_Q
    :=[\mu_{4,\xi}]_Q-[\mu_{1,\xi}]_Q
       +[-\eta_{\xi,Q},\eta_{\xi,Q}].
    \]
  }
}
\end{algorithm}

Simplicity on \(\overline N\) is checked separately on a two-dimensional cover.
{\color{black}Starting from a \(16\times16\) partition of the \((\kappa,\zeta)\) rectangle, we apply at most two successive bisections in each coordinate. On the common grid of size
\[
(16\cdot2^2)\times(16\cdot2^2)=64\times64,
\]
exact rational arithmetic verifies that the resulting cells satisfy
\[
\overline N=\bigcup_Q Q.
\]
}
Interval assembly and the verified CR/CG bounds give
\(L_{\ell,Q}\le\lambda_\ell(p)\le U_{\ell,Q}\) for all
\(p\in Q\), \(\ell=3,4,5\), {\color{black}with the following strict lower bounds:
\[
\begin{aligned}
 \min_Q(L_{4,Q}-U_{3,Q})&>0.06850,\\
 \min_Q(L_{5,Q}-U_{4,Q})&>0.09821.
\end{aligned}
\]
}

\medskip\medskip

The certified bounds obtained from the above procedure are summarized below.

\begin{certifiedresult}\label{cert:thm2}
The certified bounds in Table~\ref{tab:certified-f41-results} hold.

\begin{table}[H]
\centering
\small
\normalfont
\renewcommand{\arraystretch}{1.2}
\begin{tabular}{@{}l@{\hspace{1.8em}}l@{\hspace{0.8em}}r@{}}
\toprule
Verification & \multicolumn{2}{c@{}}{Certified inequality} \\
\midrule
Eigenvalue gaps
  & \(\inf_{\overline N}(\lambda_4-\lambda_3)\)
  & \(>0.06850\) \\
  & \(\inf_{\overline N}(\lambda_5-\lambda_4)\)
  & \(>0.09821\) \\

\addlinespace[0.5em]
Function values
  & \(a-\max\{f_{41}(x_-),f_{41}(x_+)\}\)
  & \(>0.03496\) \\
  & \(\inf_S f_{41}-a\)
  & \(>0.00723\) \\
  & \(b-\sup_P f_{41}\)
  & \(>0.01172\) \\

\addlinespace[0.5em]
Condition~\eqref{eq:boundary-regular-vertices}
  & \(\operatorname{dist}\bigl(f_{41}(\mathcal V(N)),[a,b]\bigr)\)
  & \(>0.00497\) \\
Condition~\eqref{eq:boundary-regular-edges}
  & \(\inf\limits_{\substack{E\in\mathcal E(N)\\x\in E\cap f_{41}^{-1}([a,b])}}\bigl|D_{\tau_E}\log f_{41}(x)\bigr|\)
  & \(>0.20517\) \\
\bottomrule
\end{tabular}
\caption{Certified bounds for \(f_{41}\) and the neighboring
eigenvalue gaps.}
\label{tab:certified-f41-results}
\end{table}
\end{certifiedresult}

\begin{proof}
The computations used MATLAB R2023b and the interval arithmetic library INTLAB Version~12~\cite{rump1999intlab}. The \href{https://github.com/ryendo/triangle-lambda41-typeY-certificate}{companion repository}
contains the code and verification summaries. The accompanying
\texttt{REPRODUCE.txt} describes the available checks and the additional inputs needed for a full replay.

\end{proof}

Certified Result \ref{cert:thm2} provides the desired proof of Theorem~\ref{thm:14 O or Y}.
\begin{proof}[Proof of Theorem~\ref{thm:14 O or Y}]
The positive lower bounds for $\lambda_4-\lambda_3$ and $\lambda_5-\lambda_4$ under ``Eigenvalue gaps'' in Table~\ref{tab:certified-f41-results} show that
\(\lambda_4\) is simple on \(\overline N\). By continuity, $\lambda_4$ is simple in a neighborhood of $\overline{N}$. On the other hand, the first eigenvalue $\lambda_1(p)$ is known to be simple for all $p\in\Omega$. Thus, by Lemma~\ref{lem:analyticity near simple eigenvalues}, the function $f_{41}$ is real analytic in a neighborhood of $\overline{N}$.
The remaining rows verify
\eqref{eq:boundary-regular-vertices},
\eqref{eq:boundary-regular-edges}, and the strict inequalities in
Corollary~\ref{cor:boundary-regular-path-separator}, with \(\sigma\) and \(\rho\) given by affine
parametrizations of \(S\) and \(P\), respectively.  Hence \(f_{41}\) has a Type~O or a Type~Y configuration.
Theorem~\ref{thm:typeOY} 
then 
gives the
unhearability of $\{1,4,k\}$.
\end{proof}

\begin{appendices}

\section[Smoothness properties of the eigenvalue functions]{Smoothness Properties of $p\mapsto \lambda_k(p)$}\label{app:Lipschitz}

This appendix focuses on the smoothness of the map
\[
p \mapsto \lambda_k(p)
\qquad (p\in \mathring{\Omega}).
\]
We show that $p\mapsto \lambda_k(p)$ is locally Lipschitz on $\mathring\Omega$ and real analytic in a neighborhood of any point $p_0$ where $\lambda_k(p_0)$ is simple. 

We use the affine coordinate matrix $S_{p,\tilde p}$ defined in
\eqref{eq:def-S}.
The following perturbation estimate was established in
\cite{liu2015framework} and formulated in general form in
\cite{endo2023shape}.

\begin{lemma}[Lemma~Appendix A.2 of \cite{endo2023shape}]
\label{lem:eig-perturbation-first}
For a real symmetric matrix $A$, let $\lambda_{\min}(A)$ and
$\lambda_{\max}(A)$ denote its smallest and largest eigenvalues, and let
$A^{\intercal}$ denote the transpose of $A$.
If \(\det S_{p,\tilde p}\neq 0\), then
\begin{equation*}
\lambda_{\min}\!\left(S_{p,\tilde p}^{-1}S_{p,\tilde p}^{-\intercal}\right)\lambda_k(p)
\le
\lambda_k(\tilde p)
\le
\lambda_{\max}\!\left(S_{p,\tilde p}^{-1}S_{p,\tilde p}^{-\intercal}\right)\lambda_k(p).
\end{equation*}
\end{lemma}

The perturbation estimate implies the desired local Lipschitz continuity.

\begin{lemma}\label{lem:local-Lipschitz-eigenvalue}
Let \(K\subset \Omega\) be a compact set, and fix \(k\in\N\). Then there exists a constant \(L_K>0\) such that
\begin{equation}\label{eq:local-Lipschitz-eigenvalue}
|\lambda_k(p)-\lambda_k(\tilde p)|
\le L_K\,|p-\tilde p|
\qquad
\forall\, p,\tilde p\in K.
\end{equation}
\end{lemma}

\begin{proof}
Let \(\tau_K,T_K>0\) be constants such that
\begin{equation}\label{eq:t-bounds-K}
\tau_K\le t\le T_K
\qquad
\forall\, (s,t)\in K.
\end{equation}

Let \(p=(s,t)\in K\) and \(\tilde p=(\tilde s,\tilde t)\in K\). Since \(t,\tilde t>0\), the matrix \(S_{p,\tilde p}\) is invertible, and Lemma~\ref{lem:eig-perturbation-first} yields
\begin{equation}\label{eq:perturbation-first-K}
\lambda_{\min}\!\left(S_{p,\tilde p}^{-1}S_{p,\tilde p}^{-\intercal}\right)\lambda_k(p)
\le
\lambda_k(\tilde p)
\le
\lambda_{\max}\!\left(S_{p,\tilde p}^{-1}S_{p,\tilde p}^{-\intercal}\right)\lambda_k(p).
\end{equation}

Set
\[
A_{p,\tilde p}:=S_{p,\tilde p}^{-1}S_{p,\tilde p}^{-\intercal}.
\]
From \eqref{eq:def-S},
\[
S_{p,\tilde p}^{-1}=
\begin{pmatrix}
1 & -\dfrac{\tilde s-s}{\tilde t}\\[1ex]
0 & \dfrac{t}{\tilde t}
\end{pmatrix},
\]
and hence
\[
A_{p,\tilde p}
=
\begin{pmatrix}
1+\dfrac{(\tilde s-s)^2}{\tilde t^2}
&
-\dfrac{(\tilde s-s)t}{\tilde t^2}
\\[2ex]
-\dfrac{(\tilde s-s)t}{\tilde t^2}
&
\dfrac{t^2}{\tilde t^2}
\end{pmatrix}.
\]
Let $I_2$ denote the $2\times2$ identity matrix.  Then
\[
A_{p,\tilde p}-I_2
=
\begin{pmatrix}
\dfrac{(\tilde s-s)^2}{\tilde t^2}
&
-\dfrac{(\tilde s-s)t}{\tilde t^2}
\\[2ex]
-\dfrac{(\tilde s-s)t}{\tilde t^2}
&
\dfrac{t^2-\tilde t^2}{\tilde t^2}
\end{pmatrix}.
\]

Using \eqref{eq:t-bounds-K}, we obtain
\[
\left|\frac{(\tilde s-s)^2}{\tilde t^2}\right|
\le
\frac{1}{\tau_K^2}|\tilde s-s|^2,
\qquad
\left|\frac{(\tilde s-s)t}{\tilde t^2}\right|
\le
\frac{T_K}{\tau_K^2}|\tilde s-s|,
\]
and
\[
\left|\frac{t^2-\tilde t^2}{\tilde t^2}\right|
=
\frac{|t-\tilde t|\,|t+\tilde t|}{\tilde t^2}
\le
\frac{2T_K}{\tau_K^2}|t-\tilde t|.
\]
Since \(K\) is compact, \(|\tilde s-s|\le \operatorname{diam}(K)\), and therefore
\[
|\tilde s-s|^2\le \operatorname{diam}(K)\,|\tilde s-s|
\le \operatorname{diam}(K)\,|p-\tilde p|.
\]
Hence each entry of \(A_{p,\tilde p}-I_2\) is bounded by
\(C_K|p-\tilde p|\) for some constant \(C_K>0\) depending only on \(K\).
For a $2\times2$ matrix $B=(b_{ij})$, let $\|B\|$ denote the operator norm
induced by the Euclidean norm and define its Frobenius norm by
\[
 \|B\|_{\mathrm F}:=
 \left(\sum_{i,j=1}^2|b_{ij}|^2\right)^{1/2}.
\]
Then
\[
\|B\| \le \|B\|_{\mathrm F}
\le 2 \max_{1\le i,j\le 2}|b_{ij}|,
\]
and therefore
\begin{equation}\label{eq:A-I-estimate-K}
\|A_{p,\tilde p}-I_2\|\le C_K\,|p-\tilde p|
\qquad
\forall\, p,\tilde p\in K.
\end{equation}

Since \(A_{p,\tilde p}\) is symmetric, every eigenvalue \(\mu\) of \(A_{p,\tilde p}\) satisfies
\[
|\mu-1|\le \|A_{p,\tilde p}-I_2\|.
\]
Hence \eqref{eq:A-I-estimate-K} implies
\begin{equation*}
1-C_K|p-\tilde p|
\le
\lambda_{\min}(A_{p,\tilde p})
\le
\lambda_{\max}(A_{p,\tilde p})
\le
1+C_K|p-\tilde p|.
\end{equation*}
Combining \eqref{eq:perturbation-first-K} with this bound, we obtain
\begin{equation}\label{eq:upper-bound-lam-tildep}
\lambda_k(\tilde p)
\le
\bigl(1+C_K|p-\tilde p|\bigr)\lambda_k(p)
\qquad
\forall\, p,\tilde p\in K.
\end{equation}
Interchanging the roles of \(p\) and \(\tilde p\), we also obtain
\begin{equation}\label{eq:upper-bound-lam-p}
\lambda_k(p)
\le
\bigl(1+C_K|p-\tilde p|\bigr)\lambda_k(\tilde p)
\qquad
\forall\, p,\tilde p\in K.
\end{equation}

The case \(K=\varnothing\) is vacuous.  Assume that \(K\ne\varnothing\) and
fix \(p_*\in K\).  Applying \eqref{eq:upper-bound-lam-tildep} with
\(p=p_*\) and \(\tilde p=q\) gives the uniform bound
\[
\lambda_k(q)
\le \bigl(1+C_K\operatorname{diam}K\bigr)\lambda_k(p_*)
=:M_K
\qquad\forall\,q\in K.
\]
Hence $\lambda_k$ is uniformly bounded on $K$.

If \(\lambda_k(\tilde p)\ge \lambda_k(p)\), then \eqref{eq:upper-bound-lam-tildep} yields
\[
0\le \lambda_k(\tilde p)-\lambda_k(p)
\le
C_K|p-\tilde p|\,\lambda_k(p)
\le
C_KM_K|p-\tilde p|.
\]
If \(\lambda_k(p)\ge \lambda_k(\tilde p)\), then \eqref{eq:upper-bound-lam-p} yields
\[
0\le \lambda_k(p)-\lambda_k(\tilde p)
\le
C_K|p-\tilde p|\,\lambda_k(\tilde p)
\le
C_KM_K|p-\tilde p|.
\]
Therefore, we have
\[
|\lambda_k(\tilde p)-\lambda_k(p)|
\le
C_KM_K\,|p-\tilde p|
\qquad
\forall\, p,\tilde p\in K.
\]
Hence \eqref{eq:local-Lipschitz-eigenvalue} holds with \(L_K:=C_KM_K\).
\end{proof}

\begin{lemma}\label{lem:analyticity near simple eigenvalues}
Let $p_0\in \mathring\Omega$ and assume $\lambda_k(p_0)$ is a simple eigenvalue. Then the map $p\mapsto\lambda_k(p)$ is real analytic in a neighborhood of $p_0$.   
\end{lemma}
\begin{proof}
Consider a reference triangle
\[
 \widehat{\triangle}
 :=
 \{(x,y)\in\mathbb R^2:x>0,\ y>0,\ x+y<1\}.
\]
For \(p=(s,t)\in\mathring{\Omega}\), set
\[
 \Phi_p:\widehat{\triangle}\longrightarrow\Tri^p,
 \qquad
 \Phi_p(x,y):=(x+sy,ty).
\]
Then
\[
 \Phi_p(\widehat{\triangle})=\triangle^p,
 \qquad
 D\Phi_p=
 \begin{pmatrix}
  1&s\\
  0&t
 \end{pmatrix},
 \qquad
 \det D\Phi_p=t>0.
\]
{\color{black}
The maps \(\Phi_p\) are related to the matrices defined in
\eqref{eq:def-S} by
\[
 \Phi_p=S_{p_0,p}\circ\Phi_{p_0},
\]
where \(p_0\) is fixed as in the lemma.
Thus \(\Phi_p\) is bi-Lipschitz for each fixed $p$.
The explicit formula for \(\Phi_p\) shows that
\(p=(s,t)\mapsto\Phi_p\) is affine, and hence real analytic.
}  Moreover,
\(\widehat{\triangle}\) is a bounded Lipschitz domain, so that the embedding
\[
 H_0^1(\widehat{\triangle})
 \hookrightarrow L^2(\widehat{\triangle})
\]
is compact.
For \(k\in\mathbb N\), set
\[
 \mathcal S_k
 :=
 \{p\in\mathring{\Omega}:\lambda_k(p)\text{ is simple}\}.
\]
Applying
\cite[Theorem~2.6(i)--(ii), p.~235]{LambertiLanza2006}
with the \textcolor{black}{index set} \(F=\{k\}\), and composing the
resulting analytic eigenvalue functional with
\(p\mapsto\Phi_p\), shows that \(\mathcal S_k\) is open and that
\[
 \mathcal S_k\ni p\longmapsto\lambda_k(p)
\]
is jointly real analytic in the two parameters \((s,t)\), as claimed.
\end{proof}

\end{appendices}

\section*{Acknowledgments}
\begin{sloppypar}
Lorenzo Cavallina was partially supported by JSPS KAKENHI Grant Numbers JP22K13935, JP26K17010, and JP21KK0044.\\
Ryoki Endo was partially supported by JSPS KAKENHI Grant Numbers JP24KJ1170 and JP26K22276. \\
Xuefeng Liu was partially supported by JSPS KAKENHI Grant Numbers JP24K00538, JP24K21314, and JP26K22276.
\end{sloppypar}

\bibliographystyle{abbrv_ver10a_2}
\bibliography{ver10a_2_references}

\end{document}